\documentclass[11pt]{article}

\usepackage{bm}
\usepackage{amsfonts}
\usepackage{amssymb,amsmath,amsthm, amsfonts}

\usepackage{hyperref}
\usepackage[numbers,sort&compress]{natbib}

\def\sqr#1#2{{\vcenter{\vbox{\hrule height.#2pt
              \hbox{\vrule width.#2pt height#1pt \kern#1pt \vrule width.#2pt}
          \hrule height.#2pt}}}}
\def\sqr#1#2{{\vcenter{\vbox{\hrule height.#2pt
              \hbox{\vrule width.#2pt height#1pt \kern#1pt \vrule width.#2pt}
              \hrule height.#2pt}}}}
\def\3n{\negthinspace \negthinspace \negthinspace }
\def\2n{\negthinspace \negthinspace }
\def\1n{\negthinspace }

\def\={\buildrel \triangle \over =}

\def\min{\mathop{\rm min}}
\def\exp{\mathop{\rm exp}}
\def\sup{\mathop{\rm sup}}
\def\inf{\mathop{\rm inf}}

\def\({\Big (}
\def\){\Big )}
\def\[{\Big[}
\def\]{\Big]}
\def\be{\begin{equation}}

\def\ee{\end{equation}}

\def\square#1{\vbox{\hrule\hbox{\vrule height#1%
     \kern#1\vrule}\hrule}}
\def\rectangle#1#2{\vbox{\hrule\hbox{\vrule height#1%
     \kern#2\vrule}\hrule}}

\font\tenbb=msbm10 \font\sevenbb=msbm7 \font\fivebb=msbm5

\newfam\bbfam
\scriptscriptfont\bbfam=\fivebb \textfont\bbfam=\tenbb
\scriptfont\bbfam=\sevenbb

\newtheorem{lemma}{Lemma}[section]
\newtheorem{remark}{Remark}[section]
\newtheorem{example}{Example}[section]
\newtheorem{theorem}{Theorem}[section]

\newtheorem{definition}{Definition}[section]
\newtheorem{proposition}{Proposition}[section]

\makeatletter
   
   \@addtoreset{equation}{section}
\makeatother

\title{ $L^1$ solutions to  scalar BSDEs with Poisson jumps}
\author{Weimin Jiang$^{a}$,\,\,Juan Li$^{a,b,*}$,\,\,Yan Shen$^{a,*}$ \\
{$^a$\small Shandong Province Key Laboratory of Financial Risk, School of Mathematics and Statistics,}\\
{\small  Shandong University,  Weihai 264209, P.~R.~China.}\\
{$^b$\small Research Center for Mathematics and Interdisciplinary Sciences, Shandong University,}\\
 {\small Qingdao 266237, P.~R.~China.}}
\date{}
\begin{document}
\maketitle

\begingroup
\renewcommand{\thefootnote}{\fnsymbol{footnote}}

\footnotetext[1]{\hangindent=1.8em Corresponding authors.\\
\textit{E-mail addresses:} weiminjiangsdu@163.com (W. Jiang),\ juanli@sdu.edu.cn (J. Li),\ yanshen12@mail.sdu.edu.cn (Y. Shen).}

\endgroup

\maketitle

\textbf{Abstract}. This paper  investigates the well-posedness of $L^1$ solutions to  one-dimensional backward stochastic differential equations (BSDEs) with Poisson jumps, where the generator $g$ is independent of the jump integrand $U$, and both the terminal value $\xi$ and $g(\cdot,0,0)$ are first-order integrable. First, when the generator $g$ is Lipschitz continuous in $(Y,Z)$, with a deterministic integrable Lipschitz coefficient in $Y$, and satisfies a sub-linear growth condition in $Z$, we prove the existence and the uniqueness of $L^1$ solutions by Picard iteration and a patching technique for local solutions. We then relax the Lipschitz condition in $Y$ to a two-sided Osgood condition. By constructing Lipschitz approximations of the generator and combining the Girsanov transformation with Bihari's inequality, we   establish the  well-posedness of $L^1$ solutions. For a fixed terminal condition, we also obtain a deterministic uniform error bound for $Y$ and $L^2$ error estimates for $Z$ and $U$, although the individual integrands need not be square integrable. We also give a counterexample showing that integrable data do not necessarily imply first order integrability of $U$ with respect to the compensator, even when the generator vanishes.


\section{Introduction}
 The origin of linear BSDEs can be traced back to their seminal introduction by Bismut \cite{B73} in 1973, during his work on the stochastic maximum principle.  Later on,  Pardoux and Peng  \cite{PP90} pioneered the introduction of nonlinear BSDEs of the following form:
 \begin{equation}\label{eq:1.1}
\begin{aligned}
 Y_t=\xi+\int_t^T g(s,Y_s,Z_s)ds-\int_t^T Z_sdW_s,\ \ t\in[0,T],
 \end{aligned}
\end{equation}
 where the terminal value $\xi:\Omega\rightarrow \mathbb{R}^n$ is an $\mathcal{F}_T$-measurable random variable, and the generator $g:\Omega\times[0,T]\times\mathbb{R}^n\times \mathbb{R}^{n\times d}\rightarrow \mathbb{R}^n$ is $\mathbb{F}$-progressively measurable for every fixed $(y,z)\in \mathbb{R}^n\times \mathbb{R}^{n\times d}$. They established the existence and the uniqueness theory for solutions to equation $\eqref{eq:1.1}$ when the generator satisfies a Lipschitz condition. This work laid the foundational framework for the theory of BSDEs and has found many important applications, including stochastic control  (Peng \cite{P92}), mathematical finance (El Karoui, Peng and Quenez \cite{KPQ97}), and partial differential equations (Pardoux and Peng \cite{PP92}).  Since then, many authors have worked on relaxing the Lipschitz condition and extending the well-posedness theory of BSDEs. For example, Lepeltier and San Martin \cite{LM97} established the existence of adapted solutions for BSDEs with continuous generators of linear growth. For multi-dimensional BSDEs, Fan, Jiang and Davison \cite{FJD13} studied solvability under  Osgood conditions, while Fan and Jiang \cite{FJ13} established well-posedness under weak monotonicity and general growth conditions.

The classical theory of BSDEs is based on a square integrable framework. However,  this framework may not cover financial positions with heavy tails and only finite first moments. In order to address this situation, we begin to relax the square integrability assumption and subsequently consider $L^1$ solutions to BSDEs. This not only meets the practical requirements of financial modeling but also naturally extends the classical theory based on conditional expectations. In 2003,  Briand et al. \cite{BDHPS03} first proved the existence and the uniqueness of $L^1$ solutions of multidimensional BSDEs, whose  generator $g$ satisfies a monotonicity condition and a general growth condition in $y$, together with Lipschitz continuity and a sub-linear growth condition in $z$. Since then, research on the $L^1$ solution has continued to develop.  Fan and Liu \cite{FL10} were the first to generalize  the result to the case of $\alpha$-H$\mathrm{\ddot{o}}$lder continuity in $z$ with $\alpha\in(0,1)$. Fan \cite{F18} studied well-posedness under a one-sided Osgood condition and a general growth condition in $y$, and provided the  stability result. Furthermore, Fan, Hu and Tang \cite{FHT23} employed a test function method and localization techniques to prove that  scalar BSDEs with merely integrable terminal values admit solutions when the generator has a one-sided linear growth condition in $y$ and a logarithmic sub-linear growth condition in $z$. They also provided a comparison theorem under additional monotonicity and continuity conditions, thereby demonstrating the uniqueness of the solution. Subsequently, in \cite{FHT24}, they further relaxed the logarithmic sub-linear growth condition in $z$ to an iterated logarithmic sub-linear growth condition.

Classical BSDE theory has been well developed in the continuous diffusion setting. However, it is not suitable for modeling discontinuous risks caused by sudden events such as defaults, natural disasters, and market crashes. To capture these jump risks, Poisson random measures are introduced, leading to a more general class of BSDEs with jumps (BSDEJs). Compared with classical BSDEs, BSDEJs contain an additional jump component $u$, which is used to describe and hedge discontinuous risks. As a result, BSDEJs have become an important tool in credit risk pricing, insurance mathematics, and portfolio optimization in markets with jumps (Lim and Quenez \cite{LQ11}). The study of BSDEJs began with the work of Tang and Li \cite{TL94}, who established the existence and the uniqueness of solutions under Lipschitz assumptions. Later, Barles, Buckdahn and Pardoux \cite{BBP97} investigated the well-posedness of BSDEJs and their links with integro-PDEs. Situ \cite{S97} further extended these results to non-Lipschitz generators. Further work relaxed the regularity assumptions on the generator in $y$. Sagna and Sow \cite{SS16} have extended the relevant research to  weak monotonicity conditions. Geiss and Steinicke \cite{GS18} studied the well-posedness of one-dimensional equations under an Osgood type weak monotonic condition and the assumption of linear growth. Furthermore, Sagna \cite{S19} proved the solvability  of multi-dimensional BSDEJs under the Osgood condition.

On the other hand, the integrability conditions of BSDEJs are also gradually being relaxed.  Kruse and Popier \cite{KP16,KP17} investigated the existence and the uniqueness of $L^p\ (p>1)$ solutions of BSDEJs when the generator satisfies a monotonicity condition and a general growth condition in $y$  under a general filtration, and established  a comparison theorem in the one-dimensional setting.  Yao \cite{Y17} proved the well-posedness of $L^p\ (p\in(1,2))$ solutions under the generalized monotonic condition with Osgood modulus functions and the corresponding integrability assumption. Furthermore, Kremsner and Steinicke \cite{KS22}  presented an $L^p\ (p>1)$ theory of multi-dimensional L$\mathrm{\acute{e}}$vy-driven BSDEs under time-varying Osgood-type weak monotonic conditions and general growth conditions. For   integrable data, Hassairi \cite{H22} discussed the class $(D)$ solutions of BSDEs with Poisson jumps under   Lipschitz    and   sub-linear growth conditions. In this framework, the  generator may depend on the jump integrand, and   the solution is required to satisfy a first-order integrability condition on the jump integrand with respect to the compensator. However, the  integrability of the terminal value and the generator at zero does not generally guarantee this property, even when the generator is identically zero (see Example \ref{ex3.2}). In this paper, we assume that the generator is independent of the jump integrand $u$ and use an integrability condition based on the quadratic variation of the jump martingale.

Motivated by the above works, we investigate the following  BSDEJs:
\begin{equation}\label{eq:1.2}
\begin{aligned}
Y_t=\xi+\int_t^T g(s,Y_s,Z_s)ds-\int_t^T Z_sdW_s-\int_t^T\int_E U_s(e)\tilde{N}(ds,de),\  \ \ t\in [0, T],
\end{aligned}
\end{equation}
where the terminal value $\xi:\Omega\rightarrow \mathbb{R}$ is an $\mathcal{F}_T$-measurable random variable, and the generator $g:\Omega\times[0,T]\times\mathbb{R}\times \mathbb{R}^{d}\rightarrow \mathbb{R}$ is predictable for every fixed $(y,z)\in \mathbb{R}^{1+d}$. The main goal of this paper is to study the existence and the uniqueness  of $L^1$ solutions to equation \eqref{eq:1.2} when the terminal value $\xi$ and $g(\cdot,0,0)$ are integrable. Unlike in the $L^p\ (p>1)$ framework, solutions with only integrable parameters may not have an integrable pathwise supremum. Therefore, the analysis must combine properties of class $(D)$ with moment estimates of order less than one. For the jump component, we use an integrability condition based on the quadratic variation of the jump martingale, without additionally requiring first-order integrability with respect to the compensator. We first employ Picard iteration and piece together local solutions to establish the  well-posedness of $L^1$ solutions when the generator is Lipschitz continuous in $(y,z)$, with a time-dependent Lipschitz coefficient in $y$, and has sub-linear growth  in $z$ (Theorem \ref{prop:Lip}). Building on this result, we  relax the Lipschitz condition in $y$ to a two-sided Osgood condition. By constructing a sequence of Lipschitz approximations to the generator, and combining  Girsanov's  transformation with Bihari's inequality to derive estimates for the difference between approximate solutions, we further provide error estimates for the convergence of the approximating solutions, while also proving the existence and the uniqueness  of $L^1$ solutions to equation \eqref{eq:1.2} (Theorem \ref{prop:exist} and Theorem \ref{prop:unique}).

The main contributions of this paper are twofold. First, for first-order integrable $\xi$ and $g(\cdot,0,0)$, we prove the existence and the uniqueness of  $L^1$ solutions to one-dimensional  BSDEJs, where the generator $g(t,y,z)$ is Lipschitz continuous in $y$ with a deterministic integrable function as its Lipschitz coefficient, and satisfies both a Lipschitz condition and a sub-linear growth condition in $z$. Second, we replace the Lipschitz condition in $y$ with  a two-sided Osgood condition and prove the well-posedness of $L^1$ solutions. For a fixed terminal condition, we further obtain a deterministic uniform bound for the approximation error in $Y$, together with  error estimates for $Z$ and $U$ in $\mathbb{H}^2(0,T;\mathbb{R}^d)$ and  $\mathbb{J}^2(0,T;\mathbb{R})$, respectively, although the individual integrands need not belong to these spaces.

The paper is organized as follows. In Section 2, we introduce the notation and spaces, and present the preliminary results needed for the analysis. In Section 3, we first establish the existence and the uniqueness of $L^1$ solutions to BSDEJs under Lipschitz conditions, using Picard iteration and a method of patching together local solutions. Building on this, we then relax the  Lipschitz conditions in $y$ to  a two-sided Osgood condition and investigate the well-posedness of $L^1$ solutions to the equations.

\section{Preliminaries}
Let $T>0$ be an arbitrary  finite time horizon. Let $(\Omega ,\mathcal{F}, \mathbb{P})$ be a complete probability space on which are defined a $d$-dimensional Brownian motion $W=\{ W_t\}_{ t\in[0,T]}$  and an independent Poisson random measure $N$ on $\mathbb{R}^{+}\times E.\ E=\mathbb{R} \backslash \{0\}$ is equipped with the $\sigma$-field $\mathcal{B}(E)$. The compensator $\nu(de,dt)= \lambda(de)dt$ of $N$ is such that $\big\{ \tilde{N}([0, t]\times K) = (N-\nu)([0, t]\times K) \big\}_{t\geq 0}$ is a martingale for all $K\in \mathcal{B}(E)$ satisfying $\lambda(K) < +\infty$, where $\lambda$ is a given $\sigma$-finite L$\acute{\mathrm{e}}$vy measure on $(E, \mathcal{B}(E))$, i.e., a measure on $(E, \mathcal{B}(E))$ such that $\int _{E} (1\wedge |e|^{2})\lambda(de)< +\infty$. We write $\textbf{1}_A(\cdot)$ for the indicator of set $A$. By $\mathbb{F} = \{ \mathcal{F}_t ,\ 0\leq t\leq T  \}$ we denote the filtration generated by the Brownian motion $W$ and the Poisson
random measure $N$, augmented by the  $\mathbb{P}$-null subsets of $\mathcal{F}$. 

Let us introduce the following spaces which are needed in what follows. For $p>0$, $0\leq s\leq t\leq T$,\\
\noindent$\bullet$\ $L^p_{\mathcal{F}_{t}}(\Omega;\mathbb{R}) :=\big\{\phi:\Omega \rightarrow \mathbb{R}\ |\  \phi\ \text{is an}\ {\mathcal{F}_{t}}\text{-measurable r.v. with}\ \|\phi \|_{L^p(\Omega)}:=\big(\mathbb{E}\big[|\phi|^p\big]\big)^{\frac{1}{p}\wedge 1}<+\infty\big\}$;

\noindent$\bullet$\ $\mathbb{S}^p(s,t;\mathbb{R}) :=\big\{\phi: \Omega \times [s,t]\rightarrow \mathbb{R}\ |\ \phi\ \text{is an}\ \mathbb{F}\text{-adapted}\ \text{c}\grave{\mathrm{a}}\text{dl}\grave{\mathrm{a}}\text{g}\ \text{process such that}\ \| \phi \| _{\mathbb{S}^p(s,t)}:=\big(\mathbb{E}\big[\sup_{r\in [s,t]}|\phi_r|^p\big]\big)^{\frac{1}{p}\wedge 1}<+\infty\big\}$;

\noindent$\bullet$\ $\mathbb{L}^p(s,t;\mathbb{R}):=\big\{\phi: \Omega \times [s,t]\rightarrow \mathbb{R}\ |\ \phi \ \text{is an}\ \mathbb{F}\text{-progressively measurable process with}\ \| \phi \| _{\mathbb{L}^p(s,t)}:= \big(\mathbb{E}\big[\big(\int_s^t\!|\phi_r|dr\big)^{p}\big]\big)^{\frac{1}{p}\wedge 1}<+\infty\big\}$;

\noindent$\bullet$\ $\mathbb{H}^2_{loc}(s,t;\mathbb{R}^d):=\big\{\phi: \Omega \times [s,t]\rightarrow \mathbb{R}^d\ |\ \phi \ \text{is an}\ \mathbb{F}\text{-progressively measurable process with}\ \int_s^t|\phi_r|^2dr<+\infty,\  \mathbb{P}\mbox{-a.s.}\big\}$;

\noindent$\bullet$\ $\mathbb{H}^p(s,t;\mathbb{R}^d):=\big\{\phi: \Omega \times [s,t]\rightarrow \mathbb{R}^d\ |\ \phi \ \text{is an}\ \mathbb{F}\text{-progressively measurable process with}\ \| \phi \| _{\mathbb{H}^p(s,t)}:= \big(\mathbb{E}\big[\big(\int_s^t\!|\phi_r|^2dr\big)^{\frac{p}{2}}\big]\big)^{\frac{1}{p}\wedge 1}<+\infty\big\}$;

\noindent$\bullet$\ $\mathbb{G}_{loc}^N(s,t;\mathbb{R}):=\big\{U: \Omega \times [s,t]\times E \rightarrow \mathbb{R}\ |\ U\  \text{is a}\ \mathcal{P}^{0}\otimes\mathcal{B}(E)\text{-measurable  process and}\\ \big(\int_s^\cdot\int_E\!|U_r(e)|^2N(dr,de)\big)^{\frac{1}{2}}\ \text{is a locally integrable increasing process}\big\}$;

\noindent$\bullet$\ $\mathbb{J}^p(s,t;\mathbb{R}):=\big\{U: \Omega \times [s,t]\times E \rightarrow \mathbb{R}\ |\ U\  \text{is a}\ \mathcal{P}^{0}\otimes\mathcal{B}(E)\text{-measurable  process with}\ \| U \| _{\mathbb{J}^p(s,t)}:= \big(\mathbb{E}\big[\big(\int_s^t\int_E\!|U_r(e)|^2\lambda(de)dr\big)^{\frac{p}{2}}\big]\big)^{\frac{1}{p}\wedge 1}<+\infty\big\}$;

\noindent$\bullet$\ $\mathbb{J}^p_N(s,t;\mathbb{R}):=\big\{U: \Omega \times [s,t]\times E \rightarrow \mathbb{R}\ |\ U\  \text{is a}\ \mathcal{P}^{0}\otimes\mathcal{B}(E)\text{-measurable  process with}\ \| U \| _{\mathbb{J}^p_N(s,t)}:= \big(\mathbb{E}\big[\big(\int_s^t\int_E\!|U_r(e)|^2N(dr,de)\big)^{\frac{p}{2}}\big]\big)^{\frac{1}{p}\wedge 1}<+\infty\big\}$;

\noindent where\ $\mathcal{P}^{0}$ denotes the $\sigma$-field of $\mathbb{F}$-predictable subsets on $\Omega\times [0, T ]$. For $p\ge1$, the spaces $\mathbb{S}^p(s,t;\mathbb{R}),\ \mathbb{H}^p(s,t;\mathbb{R}^d)$ and $\mathbb{J}^p_N(s,t;\mathbb{R})$ are Banach spaces, endowed with the
norms $\|\cdot\|_{\mathbb{S}^p(s,t)},$\ $\|\cdot\|_{\mathbb{H}^p(s,t)}$ and $\|\cdot\|_{\mathbb{J}_N^p(s,t)}$, respectively. Moreover, for all $p\in(0,1),\ \mathbb{S}^p(s,t;\mathbb{R}),\ \mathbb{H}^p(s,t;\mathbb{R}^d)$ and $\mathbb{J}^p_N(s,t;\mathbb{R})$ are complete metric spaces with the metrics $(Y,\bar{Y})\mapsto\|Y-\bar{Y}\|_{\mathbb{S}^p(s,t)},\ (Z,\bar{Z})\mapsto\|Z-\bar{Z}\|_{\mathbb{H}^p(s,t)}$ and $(U,\bar{U})\mapsto\|U-\bar{U}\|_{\mathbb{J}_N^p(s,t)}$, respectively.  Let $\mathcal{T}_{s,t}$ denote the set of all $\mathbb{F}$-stopping times taking values in $[s,t]$. Recall that a real-valued $\mathbb{F}$-adapted  c$\grave{\mathrm{a}}$dl$\grave{\mathrm{a}}$g  process $Y=(Y_t)_{t\in[0,T]}$ is said to be of class $(D)$ if the family $\{Y_\tau:\tau\in\mathcal{T}_{0,T}\}$ is uniformly integrable. We denote $$\|Y\|_{\mathcal{D}(s,t)}:=\sup_{\tau\in\mathcal{T}_{s,t}}\mathbb{E}[|Y_\tau|].$$
Then the space of real-valued $\mathbb{F}$-adapted  c$\grave{\mathrm{a}}$dl$\grave{\mathrm{a}}$g  processes of class $(D)$ is complete under the norm $\|\cdot\|_{\mathcal D(0,T)}$.

 Furthermore, for $t\in [0, T],\ \mathbb{E}_t[\cdot]$ denotes the conditional expectation with respect to the $\sigma$-field $\mathcal{F}_t$. We denote by $\mathbb{E}^\mathbb{Q}$ and $\mathbb{E}^\mathbb{Q}_t[\cdot]$ the expectation and the conditional expectation under the probability measure $\mathbb{Q}$, respectively.

Throughout this paper, unless otherwise stated, the $d\mathbb{P}\times dt$-null sets  in the assumptions on the generators do not depend on the spatial variables. Whenever needed, we take predictable versions of the Brownian integrands and set the generators equal to zero on a common predictable $d\mathbb{P}\times dt$-null set, outside which the corresponding assumptions hold.

For our discussion which follows, we introduce the following definitions concerning the solutions of  equation \eqref{eq:1.2}.
\begin{definition}\label{de2.1}
\normalfont
A solution of equation \eqref{eq:1.2} is a triple of processes $(Y,Z,U)$  such that $Y$ is a real-valued $\mathbb{F}$-adapted  c$\grave{\mathrm{a}}$dl$\grave{\mathrm{a}}$g process, $  Z\in \mathbb{H}^2_{loc}(0,T;\mathbb{R}^d),\ U\in \mathbb{G}_{loc}^N(0,T;\mathbb{R}),\ \int_0^T|g(s,Y_s,Z_s)|d s<+\infty,\ \mathbb{P}\mbox{-a.s.},$ and equation \eqref{eq:1.2} holds  for all $t\in[0,T],\ \mathbb{P}\mbox{-a.s.}$
\end{definition}
\begin{definition}\label{de2.2}
\normalfont
An $L^1$ solution to equation \eqref{eq:1.2}  is a solution $(Y,Z, U)$ of  equation \eqref{eq:1.2}  such that $Y$ is of class $(D)$ and  $(Y,Z,U)\in
\mathbb S^p(0,T;\mathbb R)\times\mathbb H^p(0,T;\mathbb R^d)\times\mathbb J_N^p(0,T;\mathbb R)$ for every $p\in(0,1)$.
\end{definition}
We state below some lemmas that will be used in the sequel.
\begin{lemma}\label{lem:frac}
Let $\eta\in L^1_{\mathcal{F}_{T}}(\Omega;\mathbb{R}),\ f\in \mathbb{L}^1(0,T;\mathbb{R})$. Suppose that $V$ is of class $(D)$ and that for all $t\in [0,T]$,
\begin{equation}\label{eq:2.1}
\begin{aligned}
 V_t=\eta+\int_t^Tf_sd s-(M_T-M_t),
\end{aligned}
\end{equation}
where $M$ is a local martingale with $M_0=0$. Then $M$ is uniformly integrable and for every $\beta\in(0,1)$,
\begin{equation}\label{eq:frac}
\begin{aligned}
 \mathbb{E}\Big[\sup_{ t\in[0, T]}|V_t|^\beta\Big]\le\frac{b^\beta}{1-\beta},\ \ \ \ \mathbb{E}\big[[M]_T^{\frac{\beta}{2}}\big]\le C_\beta b^\beta,
\end{aligned}
\end{equation}
where $b:=\mathbb{E}[|\eta|]+\mathbb{E}[\int_0^T|f_s|d s]$. If $M_t=\int_0^tZ_s dW_s+\int_0^t\int_EU_s(e)\tilde{N}(ds,de),\ t\in[0,T]$, then we have
\begin{equation}\label{eq:fracZU}
\begin{aligned}
 \|Z\|_{ \mathbb{H}^\beta(0,T)}+\|U\|_{ \mathbb{J}_N^\beta(0,T)}\le C_\beta b^\beta.
\end{aligned}
\end{equation}
\end{lemma}
\begin{proof}
 For all $\tau\in \mathcal{T}_{0,T}$,  from equation \eqref{eq:2.1} we get
$$ M_\tau=V_\tau-V_0+\int_0^\tau f_sd s.$$
Since the family $\{V_\tau:\tau\in \mathcal{T}_{0,T}\}$ is uniformly integrable and $f\in \mathbb{L}^1(0,T;\mathbb{R})$, the  local martingale $M$ is of class $(D)$ and hence $M$ is a uniformly integrable martingale. Taking the conditional expectation $\mathbb{E}_t[\cdot]$ in equation \eqref{eq:2.1} yields
\begin{equation}\label{eq:2.4}
\begin{aligned}
 V_t=\mathbb{E}_t\Big[\eta+\int_t^Tf_sd s\Big],\ \ \ t\in[0,T].
 \end{aligned}
\end{equation}
We define $X:=|\eta|+\int_0^T|f_s|d s$ and $L_t:=\mathbb{E}_t[X]$ for all $t\in [0,T]$. Then  $\mathbb{E}[ L_T]=b$ and $|V_t|\le L_t$ for all $t\in[0,T]$. By \cite[Lemma 6.1]{BDHPS03}, we obtain
$$
\mathbb{E}\Big[\sup_{ t\in[0, T]}|V_t|^\beta\Big]\le\mathbb{E}\Big[\sup_{ t\in[0, T]}|L_t|^\beta\Big]\le\frac{b^\beta}{1-\beta}.
$$
Next, we prove $\mathbb{E}\big[[M]_T^{\frac{\beta}{2}}\big]\le C_\beta b^\beta$. We choose a  partition $\pi_n:0=t_0^n<\cdots<t_{k_n}^n=T$ such that $|\pi_n|\rightarrow 0$, and denote
$$ S_n:=\Big(\sum_{i=1}^{k_n}|M_{t_i^n}-M_{t_{i-1}^n}|^2\Big)^{\frac{1}{2}}.$$
Then by the weak $(1,1)$ inequality \cite{O11} for discrete-time martingales, we have
$$ \delta\mathbb{P}(S_n>\delta)\le C\mathbb{E}[|M_T|],\ \ \ \delta>0.$$
 As  $S_n^2\rightarrow[M]_T$ in probability, it follows that 
$$\mathbb{P}\big([M]_T^{\frac{1}{2}}>\delta\big)\le\min\Big\{1,\frac{C\mathbb{E}[|M_T|]}{\delta}\Big\}.$$
If $\mathbb{E}[|M_T|]=0$, the result is immediate. Otherwise, define $h_0:=C\mathbb{E}[|M_T|]$. Then we have
\begin{equation*}
\begin{aligned}
 \mathbb{E}\big[[M]_T^{\frac{\beta}{2}}\big]
 &=\beta\int_0^\infty\delta^{\beta-1}\mathbb{P}\big([M]_T^{\frac{1}{2}}>\delta\big)d\delta
 \le\beta\int_0^{h_0}\delta^{\beta-1}d\delta
  +\beta h_0\int_{h_0}^\infty\delta^{\beta-2}d\delta
 =\frac{h_0^\beta}{1-\beta}.
\end{aligned}
\end{equation*}
Now we define $H:=\eta+\int_0^Tf_sd s$. From equations \eqref{eq:2.1} and \eqref{eq:2.4},  together with $M_0=0$, we get
$$M_t=\mathbb{E}_t[H]-\mathbb{E}_0[H],\ \ \ \
\mathbb{E}[|M_T|]\le\mathbb{E}[|H|]+\mathbb{E}[|\mathbb{E}_0[H]|]\le2b.$$
Hence, we obtain $\mathbb{E}\big[[M]_T^{\frac{\beta}{2}}\big]\le \frac{C^\beta}{1-\beta}\mathbb{E}[|M_T|]^\beta\le C_\beta b^\beta$.

Finally, if $M_t=\int_0^tZ_s dW_s+\int_0^t\int_EU_s(e)\tilde{N}(ds,de),\ t\in[0,T]$, then we have
$$ [M]_T=\int_0^T|Z_s|^2d s+ \int_0^T\int_{ E}|U_s(e)|^2N(d s,d e).$$
Combining this with estimate \eqref{eq:frac}, we obtain
$$\|Z\|_{ \mathbb{H}^\beta(0,T)}+\|U\|_{\mathbb{J}_N^\beta(0,T)}
 \le2\mathbb{E}\big[[M]_T^{\frac{\beta}{2}}\big]\le C_\beta b^\beta.$$
This proves inequality \eqref{eq:fracZU}. This completes the proof.
\end{proof}
\begin{remark}\label{re2.1}
\normalfont
In inequality \eqref{eq:fracZU}, $\mathbb{J}_N^\beta(0,T;\mathbb{R})$ cannot in general be replaced by $\mathbb{J}^\beta(0,T;\mathbb{R})$. To see this, let $T=1$, choose $E_0\in \mathcal{B}(E)$ with $0<\lambda(E_0)<+\infty$, and define $U_t(e):=(1-t)^{-\frac{3}{4}}\textbf{1}_{E_0}(e)$ for $t\in[0,1)$, with $U_1(e):=0$.  We define $M_t:=\int_0^t\int_EU_s(e)\tilde{N}(ds,de)$. By the triangle inequality and the compensation formula, we get
$$\mathbb{E}\Big[\sup_{t\in[0,1]}|M_t|\Big]\le 2\int_0^1\int_E|U_t(e)|\lambda(de)dt=8\lambda(E_0)<+\infty.$$
 Thus $M$ is a local martingale of class $(D)$, and hence a uniformly integrable martingale. Taking $g=0$ and $\xi=M_1$, we see that the triple $(M,0,U)$ satisfies \eqref{eq:1.2}. By Lemma \ref{lem:frac},  it is an $L^1$ solution and $U\in \mathbb{J}_N^\beta(0,1;\mathbb{R})$ for every $0<\beta<1$. Since
$$\int_0^1\int_E|U_t(e)|^2\lambda(de)dt=\lambda(E_0)\int_0^1(1-t)^{-\frac{3}{2}}dt=+\infty,$$
we have $U\notin \mathbb{J}^\beta(0,1;\mathbb{R})$ for all $0<\beta<1$.
\end{remark}

\begin{lemma}\label{lem:tanaka}
Under the assumptions of Lemma \ref{lem:frac},  suppose that there exist a deterministic nonnegative  integrable  function $l:[0,T]\rightarrow [0,+\infty)$ and a nonnegative process $r:\Omega\times[0,T]\rightarrow [0,+\infty)$  with $r\in \mathbb{L}^1(0,T;\mathbb{R})$ such that for all $ t\in[0,T]$,
\begin{equation}\label{eq:sign}
\begin{aligned}
 \mathrm{sgn}(V_t)f_t\le l_t|V_t|+r_t,\ \ \ d\mathbb{P}\times dt\mbox{-a.s.}
\end{aligned}
\end{equation}
Then for every  $\tau\in \mathcal{T}_{0,T}$, we have
\begin{equation}\label{eq:cond}
\begin{aligned}
 |V_\tau|\le \mathbb{E}_\tau\Big[e^{\int_\tau^Tl_tdt}|\eta|+\int_\tau^Te^{\int_\tau^tl_vd v}r_td t\Big].
\end{aligned}
\end{equation}
In particular, if $\eta=0$ and $r\in \mathbb{L}^p(0,T; \mathbb{R})$ for $ p>1$, then we obtain
\begin{equation}\label{eq:Sp}
\begin{aligned}
 \|V\|_{\mathbb{S}^p(0,T)}\le e^{\int_0^Tl_td t}\frac p{p-1}\|r\|_{\mathbb{L}^p(0,T)}.
\end{aligned}
\end{equation}
\end{lemma}
\begin{proof}
Applying Tanaka's formula \cite{P05}  for $V$ with the convention $\mathrm{sgn}{0}=0$, we obtain
$$ |V_t|=|V_0|-\int_0^t\mathrm{sgn}(V_{s-})f_sd s+\int_0^t\mathrm{sgn}(V_{s-})d M_s+L_t^V+R_t^V,$$
where $L^V$ denotes the symmetric local time of $V$  at zero and $R_t^V:=\sum_{s\in(0, t]}\big(|V_s|-|V_{s-}|-\mathrm{sgn}(V_{s-})\Delta V_s\big).$
By the convexity of the function $x\mapsto |x|$, then  $R^V$ is increasing. For $t\in [0,T]$, we define
$$ A_t:=\int_0^tl_sd s,\ \ \  J_t:=\int_0^te^{A_s}\mathrm{sgn}(V_{s-})d M_s, \ \ \  K_t:=\int_0^te^{A_s}d(L_s^V+R_s^V).$$
Then $J$  is a local martingale and $K$ is increasing. Applying It$\mathrm{\hat{o}}$'s formula to $e^{A_t}|V_t|$ and using  inequality \eqref{eq:sign}, we obtain
\begin{equation}\label{eq:tanakaDrift}
\begin{aligned}
 d\big(e^{A_t}|V_t|\big)= e^{A_t}\{l_t|V_t|-\mathrm{sgn}(V_{t-})f_t\}d t+d J_t+d K_t
 \ge -e^{A_t}r_td t+d J_t+d K_t.
\end{aligned}
\end{equation}
Fix $\tau\in \mathcal{T}_{0,T}$. Define $J_t^\tau:=J_t-J_{t\wedge\tau}$. Then $J^\tau$ is a local martingale, thus there exists an increasing  sequence of stopping times $\{\lambda_j\}_{j\ge 1}$ with values in $[0,T]$ such that  $\lambda_j= T$ for all sufficiently large $j$, $\mbox{a.s.}$, and $\{J^\tau_{t\wedge\lambda_j}\}_{t\in[0,T]}$ is a uniformly  integrable martingale. We denote $\sigma_j:=\tau\vee\lambda_j$. Then $\sigma_j\ge\tau$, and $\sigma_j=T$ for all sufficiently large $j$, $ \mbox{a.s.}$  Moreover,
$$J_{\sigma_j}-J_\tau=J_{\lambda_j}-J_{\lambda_j\wedge\tau}=J_{T\wedge\lambda_j}^\tau,\ \ \ \ \mathbb{E}_\tau[J_{\sigma_j}-J_\tau]=\mathbb{E}_\tau[J_{T\wedge\lambda_j}^\tau]=J_{\tau\wedge\lambda_j}^\tau=0.$$
 Integrating \eqref{eq:tanakaDrift} over $[\tau,\sigma_j]$, using the monotonicity of $K$  and taking the conditional expectation $\mathbb{E}_\tau[\cdot]$ with $\tau\in T_{0,T}$  yields
\begin{equation}\label{eq:locCond}
\begin{aligned}
 e^{A_\tau}|V_\tau|\le \mathbb{E}_\tau\Big[e^{A_{\sigma_j}}|V_{\sigma_j}|+\int_\tau^{\sigma_j}e^{A_s}r_sd s\Big].
\end{aligned}
\end{equation}
Since  $\sigma_j=T$ for all sufficiently large $j$, $ \mbox{a.s.}$, and $V$ is of  class $(D),\ e^{A_{\sigma_j}}|V_{\sigma_j}|\rightarrow e^{A_{T}}|\eta|$ in $L^1_{\mathcal{F}_T}(\Omega;\mathbb{R})$. Moreover, by the dominated convergence theorem, we obtain $\int_\tau^{\sigma_j}e^{A_s}r_sd s \rightarrow\int_\tau^T e^{A_s}r_sd s$ in $L^1_{\mathcal{F}_T}(\Omega;\mathbb{R}).$ Since conditional expectation is a contraction in $L^1$, letting $j\rightarrow\infty$ in inequality \eqref{eq:locCond} yields
$$ e^{A_\tau}|V_\tau|\le \mathbb{E}_\tau\Big[e^{A_T}|\eta| +\int_\tau^Te^{A_s}r_sd s\Big],\ \ \ \tau\in T_{0,T},$$
which implies that inequality \eqref{eq:cond} holds. If $\eta=0$, taking $ \tau=t$ in \eqref{eq:cond}, we have $|V_t|\le e^{A_T}\mathbb{E}_t[\int_0^Tr_sds]$ for all $t\in[0,T]$. From Doob's inequality  we obtain
$$
 \|V\|_{ \mathbb{S}^p(0,T)}\le e^{A_T}\Big\|\sup_{t\in[0,T]}\mathbb{E}_t\Big[\int_0^Tr_sds\Big]\Big\|_{L^p(\Omega)} \le e^{A_T}\frac p{p-1}\|r\|_{\mathbb{L}^p(0,T)},
$$
that is estimate \eqref{eq:Sp}. This completes the proof.
\end{proof}
The following lemma is a backward version of Bihari's inequality (see \cite[Lemma 2]{F18} for more details).
\begin{lemma}\label{lem:bihari}
Suppose that $m:[0,T]\rightarrow [0,+\infty)$ is a bounded measurable  function and that there exist a constant $\kappa\ge0$, a nonnegative integrable function $a:[0,T]\rightarrow [0,+\infty)$ and a continuous nondecreasing concave function $\rho:[0,+\infty)\to[0,+\infty)$  satisfying $\rho(0)=0,\ \rho(u)>0$ for $ u>0$ and $\int_{0+}\frac{1}{\rho(u)}d u=+\infty$ such that
$$ m(t)\le \kappa+\int_t^Ta_s\rho(m(s))d s,\ \  \ t\in[0,T].$$
If $\kappa>0$, then $ m(t)\le v_\kappa(t):=\Psi^{-1}\big(\Psi(\kappa)+\int_t^Ta_sd s\big),$ where $\Psi(x)=\int_1^x\frac{d u}{\rho(u)},\ x>0,$ is a continuous strictly increasing function with values in $\mathbb{R}$, and $\Psi^{-1}$ denotes the inverse function of $\Psi$. If $\kappa = 0$, then $m(t) = 0$ for all $t \in [0,T]$. Moreover, let $v_0:=0$, then we have $v_\kappa(0)\downarrow0$ as $\kappa\downarrow0$.
\end{lemma}

\section{The existence and the uniqueness of the  solution}
In this section, we study the existence and the uniqueness of $L^1$ solutions first under a  Lipschitz condition in $y$ and then under a two-sided Osgood condition in $y$. In both cases, we consider the following equation
\begin{equation}\label{eq:3.1}
\begin{aligned}
Y_t=\xi+\int_t^T g(s,Y_s,Z_s)ds-\int_t^T Z_sdW_s-\int_t^T\int_E U_s(e)\tilde{N}(ds,de),\  \ \ t\in [0, T].
\end{aligned}
\end{equation}
For notational convenience, a  BSDEJ of the form \eqref{eq:3.1} will be referred to as the equation associated with the pair $(\xi,g)$, where $g$ denotes the generator and $\xi$ the terminal condition.
\subsection{The well-posedness under the Lipschitz condition}
In this subsection, we first establish the well-posedness  when the generator is independent of  $z$ and  Lipschitz in $y$. We then use Picard  iteration to construct  local solutions to equation \eqref{eq:3.1} and piece them  together  to obtain an  $L^1$ solution on the whole interval $[0,T]$.

Let $\xi: \Omega \rightarrow \mathbb{R}$  be $\mathcal{F}_T$-measurable, and let $g:=g(\omega,t,y,z):\Omega \times[0,T]\times \mathbb{R}\times\mathbb{R}^d \rightarrow \mathbb{R}$  be $\mathcal{P}^0\otimes \mathcal{B}(\mathbb{R}^{1+d})$-measurable. We make the following assumptions. \\
$\mathrm{(A1)}$ There exist  a  nonnegative integrable function $l:[0,T]\rightarrow [0,+\infty)$ and a constant $L\ge0$ such that, for all $t\in [0,T],\ y,\ \bar{y}\in \mathbb{R},$ and $ z,\ \bar{z}\in \mathbb{R}^d,$
$$|g(t,y,z)-g(t,\bar{y},\bar{z})|\le l_t|y-\bar{y}|+L|z-\bar{z}|,\ \ \ d\mathbb{P}\times dt\mbox{-a.e.}$$
$\mathrm{(A2)}$ There exist constants $C>0,\ \alpha\in(0,1)$, a  nonnegative integrable function $k:[0,T]\rightarrow [0,+\infty)$  and a nonnegative  process $h\in \mathbb{L}^1(0,T;\mathbb{R})$ such that,  for all $t\in [0,T],\ y\in \mathbb{R},$ and $ z\in \mathbb{R}^d$,
$$|g(t,y,z)-g(t,y,0)|\le k_t+C(h_t+|y|+|z|)^\alpha,\ \ \ d\mathbb{P}\times dt\mbox{-a.e.}$$
 $\mathrm{(A3)}$ $\xi\in L^1_{\mathcal{F}_T}(\Omega;\mathbb{R})$ and $\mathbb{E}[\int_0^T|g(t,0,0)|d t]<+\infty$.
\begin{example}\label{ex3.1}
\normalfont
For all $t\in [0,T],\ y\in \mathbb{R},$ and $ z\in \mathbb{R}^d,$ consider the following generator
$$g(t,y,z)=t^{\frac{1}{2}}y+(1+|z|)^{\frac{1}{2}}.$$
It is straightforward to verify that $g$ satisfies Assumptions  (A1)-(A2) with $l_t=t^{\frac{1}{2}},\ L=\frac{1}{2},\ k\equiv0,\ C=1,\ h\equiv1$ and $\alpha=\frac{1}{2}$.  Since $g(t,0,0)=1$, (A3) holds  for every $\xi\in L^1_{\mathcal{F}_T}(\Omega;\mathbb{R})$.
\end{example}
We first consider the case where  the generator is independent of $z$.
\begin{lemma}\label{lem:yLip}
Let $0\le r\le s\le T,\ \eta\in L^1_{\mathcal{F}_s}(\Omega;\mathbb{R})$, and let $F:\Omega\times [r,s]\times \mathbb{R}\rightarrow \mathbb{R}$ be $\mathcal{P}^0\otimes \mathcal{B}(\mathbb{R})$-measurable with $\mathbb{E}[\int_r^s|F(t,0)|d t]<+\infty$. Suppose that there exists a nonnegative integrable function $l:[r,s]\rightarrow [0,+\infty)$ such that, for all $t\in [r,s],\ y,\ \bar{y}\in \mathbb{R},$
$$ |F(t,y)-F(t,\bar{y})|\le l_t|y-\bar{y}|,\ \ \ d\mathbb{P}\times dt\mbox{-a.e.}$$
 Then the following equation
\begin{equation}\label{eq:3.2}
\begin{aligned}
Y_t=\eta+\int_t^sF(v,Y_v)d v-(M_s-M_t),\ \ \  t\in[r,s],\ \ \ \ M_r=0,
\end{aligned}
\end{equation}
has a unique solution $(Y,M)$, where $Y$ is of class $(D)$ and $M$ is a local martingale. Moreover,  $M$ is uniformly integrable and has a unique representation with respect to $W$ and $\tilde{N}$. This  resulting triple $(Y,Z,U)$ belongs to $ \mathbb{S}^\beta(r,s;\mathbb{R})\times \mathbb{H}^\beta(r,s;\mathbb{R}^d)\times \mathbb{J}_N^\beta(r,s;\mathbb{R})$ for every $\beta\in(0,1)$.

\end{lemma}
\begin{proof}
We first assume that $\int_r^sl_vd v<1$. By the Lipschitz continuity of $F$, for every class $(D)$ process $y$, we have
\begin{equation}\label{eq:Fint}
\begin{aligned}
 \mathbb{E}\Big[\int_r^s|F(v,y_v)|dv\Big]\le\ &\mathbb{E}\Big[\int_r^s|F(v,0)|dv\Big]+\int_r^sl_v\mathbb{E}[|y_v|]dv\\
 \le\ &\mathbb{E}\Big[\int_r^s|F(v,0)|dv\Big]+\|y\|_{\mathcal{D}(r,s)}\int_r^sl_vdv<+\infty.
\end{aligned}
\end{equation}
Therefore, for any class $(D)$ process $y$, we define $H_y:=\eta+\int_r^sF(v,y_v)dv\in L^1_{\mathcal{F}_s}(\Omega;\mathbb{R})$ and
\begin{equation}\label{eq:Phi}
\begin{aligned}
 (\Phi y)_t:=\mathbb{E}_t[H_y]-\int_r^tF(v,y_v)dv =\mathbb{E}_t\Big[\eta+\int_t^sF(v,y_v)dv\Big],\ \ \ t\in[r, s].
\end{aligned}
\end{equation}
Since the uniformly integrable martingale $\mathbb{E}[H_y|\mathcal{F}_{\cdot}]$ has a c$\mathrm{\grave{a}}$dl$\mathrm{\grave{a}}$g  version,  $\int_r^{\cdot} F(v,y_v)dv$ is continuous and inequality \eqref{eq:Fint} holds, $\Phi y$ is an adapted process of class $(D)$. Thus the mapping $\Phi$ maps  class $(D)$  into itself. Moreover, by the Lipschitz continuity of $F$, for any $\tau\in\mathcal{T}_{r,s}$,  and any class $(D)$ processes $ y,\ \bar{y}$, we have
\begin{equation*}
\begin{aligned}
 \mathbb{E}\big[\big|(\Phi y)_\tau-(\Phi \bar{y})_\tau\big|\big]\le \mathbb{E}\Big[\int_\tau^s|F(v,y_v)-F(v,\bar{y}_v)|dv\Big] \le \int_r^sl_v\mathbb{E}[|y_v-\bar{y}_v|]dv\le \|y-\bar{y}\|_{\mathcal{D}(r,s)}\int_r^sl_vdv.
\end{aligned}
\end{equation*}
Taking the supremum over $\tau$ gives
$$ \|\Phi y-\Phi \bar{y}\|_{\mathcal{D}(r,s)}\le \|y-\bar{y}\|_{\mathcal{D}(r,s)}\int_r^sl_vdv.$$
As $\int_r^sl_vdv<1,\ \Phi$ is a contraction mapping on the Banach space of class $(D)$ processes, and hence has a unique fixed point $Y$. For $t\in[r, s]$, we define $ M_t:=\mathbb{E}_t[H_Y]-\mathbb{E}_r[H_Y].$ Then $M_r=0,\ M$ is uniformly integrable, and $Y_s=\eta$. Subtracting equation \eqref{eq:Phi} at $s$ and $t$,  and combining this with the definition of $M$, we obtain
$$ Y_t=\eta+\int_t^sF(v,Y_v)dv-(M_s-M_t),\ \ \ t\in[r, s].$$
 Therefore, equation \eqref{eq:3.2} admits a unique solution $(Y,M)$, where $Y$ is of class $(D)$ and $M$ is a uniformly integrable martingale.

For a general $l$, we choose a partition $r=t_0<t_1<\cdots<t_n=s$ such that $\int_{t_{i-1}}^{t_i}l_vdv<1$ for each $i=1,2,...,n$. On the interval $[t_{n-1},s]$, by repeating the above argument with terminal value  $\eta$, we obtain  a unique solution on this interval. Since the value at $t_{n-1}$ is integrable, we can repeat the same argument on $[t_{n-2},t_{n-1}]$ to obtain  a unique solution on this interval. By continuing this process backward in time over finitely many steps and piecing together these local solutions, we obtain a solution $(Y,M)$ defined on the entire  interval. Because the number of subintervals is finite,  $Y$ belongs to the class $(D)$ and $M$ is a uniformly integrable martingale.

For uniqueness, we let $(Y^1,M^1)$ and $(Y^2,M^2)$ be two solutions of equation \eqref{eq:3.2} such that both $Y^1$ and $Y^2$ are of class $(D)$.  For all $t\in[r,s]$, we define $\bar{Y}_t:=Y^1_t-Y^2_t,\ f_t:=F(t,Y^1_t)-F(t,Y^2_t),\ \bar{M}_t:=M^1_t-M^2_t.$ Then  $\bar{Y}$ is of class $(D)$ and satisfies
$$\bar{Y}_t=\int_t^sf_vdv-(\bar{M}_s-\bar{M}_t),\ \ \ t\in[r,s].$$
By the Lipschitz continuity of $F$, we have $|f_t|\le l_t|\bar{Y}_t|$ for all $t\in[r,s]$. Applying Lemma \ref{lem:tanaka} on $[r,s]$ with zero terminal value, we get  $\bar{Y}_t=0,\ t\in [r,s],\ \mathbb{P}\mbox{-a.s.}$ Moreover, using the difference equation and $\bar{M}_r=0$, we conclude  that $\bar{M}=0$. This proves uniqueness.

Finally, by the predictable representation theorem for local martingales (see \cite[Theorem III.4.34]{JS03} and \cite[Section 2.4]{D13}), there exists a unique pair $(Z,U)\in \mathbb{H}^2_{loc}(r,s; \mathbb{R}^d)\times \mathbb{G}^N_{loc}(r,s; \mathbb{R})$ such that
$$ M_t=\int_r^tZ_vd W_v+\int_r^t\int_{ E}U_v(e)\tilde{N}(dv,de),\ \ \ t\in [r,s].$$
The desired moment estimates follow from equation \eqref{eq:Fint} and Lemma \ref{lem:frac}. This completes the proof.
\end{proof}
Next, we present the moment estimates of the solution.
\begin{lemma}\label{lem:pDiff}
Let $p>1$, and let $D$ be an adapted c$\grave{a}$dl$\grave{a}$g process of class $(D)$ satisfying
\begin{equation}\label{eq:3.5}
\begin{aligned}
dD_t=-f_tdt+dQ_t,\ \ \  t\in[r,s],\ \ \ D_s=0,
\end{aligned}
\end{equation}
where $Q_t:=\int_r^t\Delta Z_v dW_v+\int_r^t\int_E\Delta U_v(e)\widetilde{N}(dv,de)$ is a local martingale. Suppose that there exist a deterministic nonnegative integrable function $l:[r,s]\to[0,+\infty)$ and a nonnegative  process $R\in \mathbb{L}^p(r,s;\mathbb{R})$ such that, for all $t\in[r,s]$,
 $$|f_t|\le l_t|D_t|+R_t,\ \ \  d\mathbb{P}\times dt\mbox{-a.e.}$$  Then we have
\begin{equation}\label{eq:pDiff}
\begin{aligned}
 \|D\|_{\mathbb{S}^p(r,s)}+\|\Delta Z\|_{\mathbb{H}^p(r,s)}+
 \|\Delta U\|_{\mathbb{J}_N^p(r,s)}\le C_{p,B}\|R\|_{\mathbb{L}^p(r,s)},
\end{aligned}
\end{equation}
where $B:=\int_r^sl_td t$.
\end{lemma}
\begin{proof}
Because $D$ belongs to the class $(D)$ and $R\in\mathbb{L}^p(r,s;\mathbb{R})$, we have
$$ \mathbb{E}\Big[\int_r^s|f_t|d t\Big]\le\int_r^sl_t\mathbb{E}[|D_t|]dt+\mathbb{E}\Big[\int_r^sR_tdt\Big]
\le B\|D\|_{\mathcal{D}(r,s)}+\mathbb{E}\Big[\int_r^sR_tdt\Big]<+\infty.$$
By  Lemma \ref{lem:frac}, we know that $Q$ is  uniformly integrable.  As  $\mathrm{sgn}(D_t)f_t\le|f_t|\le l_t|D_t|+R_t$, applying Lemma \ref{lem:tanaka}, we obtain
\begin{equation}\label{eq:DSp}
\begin{aligned}
 \|D\|_{ \mathbb{S}^p(r,s)}\le \frac {pe^B }{p-1}\|R\|_{\mathbb{L}^p(r,s)}.
\end{aligned}
\end{equation}
Integrating \eqref{eq:3.5} and using $Q_r=0$ and $D_s=0$, we obtain $Q_s=D_s-D_r+\int_r^sf_vdv$. Furthermore, by  Minkowski's inequality and $|f_t|\le l_t|D_t|+R_t$ for $t\in[r,s]$,  we have
\begin{equation}\label{eq:3.8}
\begin{aligned}
 \|Q_s\|_{L^p(\Omega)}\le\|D\|_{\mathbb{S}^p(r,s)}+ \|f\|_{\mathbb{L}^p(r,s)}\le\ & (1+B)\|D\|_{\mathbb{S}^p(r,s)}+\|R\|_{\mathbb{L}^p(r,s)}\\
  \le\ & \Big((1+B)e^B\frac {p}{p-1}+1\Big)\|R\|_{\mathbb{L}^p(r,s)}.
\end{aligned}
\end{equation}
As $Q$ is a uniformly integrable martingale,  by BDG's inequality and Doob's inequality, we obtain
\begin{equation*}
\begin{aligned}
  \big\|[Q]_s^{\frac{1}{2}}\big\|_{L^p(\Omega)}\le  C_p\Big\|\sup_{t\in[r, s]}|Q_t|\Big\|_{L^p(\Omega)}\le C_p\frac p{p-1}\|Q_s\|_{L^p(\Omega)}.
\end{aligned}
\end{equation*}
Combining $ [Q]_s=\int_r^s|\Delta Z_t|^2d t+\int_r^s\int_{ E}|\Delta U_t(e)|^2N(dt,de)$  and estimates \eqref{eq:DSp} and \eqref{eq:3.8}, we obtain estimate \eqref{eq:pDiff}.
This completes the proof.
\end{proof}
\begin{theorem}\label{prop:Lip}
Under assumptions (A1)-(A3), the BSDEJ \eqref{eq:3.1} admits a unique $L^1$ solution $(Y,Z,U)$.
\end{theorem}
\begin{proof}
Fix $1<p<\min\{2,\frac{1}{\alpha}\}$, and denote $ B_0:=\int_0^Tl_td t.$ Let $[r,s]\subset[0,T]$ with $s-r\le\delta$, and let $\eta\in L^1_{ \mathcal{F}_s}(\Omega;\mathbb{R})$. We will choose $\delta$ below, depending only on $p,\ B_0,\ L$.

Step 1: Estimates of the differences between successive Picard iterates. Let $Z^0:=0$. For each $j\ge 0$, we consider the following equation
\begin{equation}\label{eq:Picard}
\begin{aligned}
 Y_t^{j+1}=\eta+\int_t^sg(v,Y_v^{j+1},Z_v^j)dv-\int_t^sZ_v^{j+1}dW_v-\int_t^s\int_{ E}U_v^{j+1}(e)\tilde{N}(dv,de),\ \ t\in[r,s].
\end{aligned}
\end{equation}
First, by induction, we know that for each $j\ge 0$, equation \eqref{eq:Picard} has a unique $L^1$ solution. Indeed, for $j=0$, this follows from Lemma  \ref{lem:yLip}. Suppose that $(Y^j,Z^j,U^j)$ is the unique $L^1$ solution obtained at the preceding step. By assumption (A1), we conclude that $g(t,y,Z_t^j)$ is  Lipschitz  continuous in $y$ with coefficient $l_t$. Using assumption (A2) and H$\mathrm{\ddot{o}}$lder's inequality, we get
\begin{equation*}
\begin{aligned}
 \mathbb{E}\Big[\int_r^s|g(t,0,Z_t^j)|dt\Big]
 \le\ &\mathbb{E}\Big[\int_r^s\big(|g(t,0,0)|+k_t+C\big(h_t+|Z_t^j|\big)^\alpha \big)dt\Big]\\
 \le\ &\mathbb{E}\Big[\int_r^s|g(t,0,0)|dt\Big]+\int_r^sk_tdt+C\mathbb{E}\Big[\int_r^sh_t^\alpha dt\Big]+C\mathbb{E}\Big[\int_r^s|Z_t^j|^\alpha dt\Big]\\
 \le\ &\mathbb{E}\Big[\int_r^s|g(t,0,0)|dt\Big]+\int_r^sk_tdt+C\delta^{1-\alpha}\mathbb{E}\Big[\Big(\int_r^sh_tdt\Big)^\alpha \Big]\\
 &+C\delta^{1-\frac{\alpha}{2}}\mathbb{E}\Big[\Big(\int_r^s|Z_t^j|^2 dt\Big)^{\frac{\alpha}{2}}\Big]<+\infty.
\end{aligned}
\end{equation*}
Therefore,  Lemma \ref{lem:yLip} yields   a unique $L^1$ solution $(Y^{j+1},Z^{j+1},U^{j+1})$ to \eqref{eq:Picard}. By induction, we know that equation \eqref{eq:Picard} has a unique $L^1$ solution $(Y^{j+1},Z^{j+1},U^{j+1})$ for every $j\ge 0$.

 For $j\ge1$ and $t\in[r,s]$, we define
\begin{equation*}
\begin{aligned}
 \Delta Y^j_t\ &:=Y^{j+1}_t-Y^j_t,\ \ \ \Delta Z^j_t:=Z^{j+1}_t-Z^j_t,\ \ \ \Delta U_t^j:=U^{j+1}_t-U^j_t,\\
 Q_t^j\ &:=\int_r^t\Delta Z_v^jdW_v+\int_r^t\int_{ E}\Delta U_v^j(e)\tilde{N}(dv,de).
\end{aligned}
\end{equation*}
Then $\Delta Y_s^j=0,\ Q_r^j=0$, and $d\Delta Y_t^j=-f_t^jdt+dQ_t^j$ for all $t\in[r,s]$, where
\begin{equation*}
\begin{aligned}
 f_t^j:=\ &g(t,Y_t^{j+1},Z_t^j)-g(t,Y_t^j,Z_t^{j-1}).
\end{aligned}
\end{equation*}
By assumptions (A1)-(A2), for all $t\in[r,s]$, we obtain $|f_t^j|\le l_t|\Delta Y_t^j|+R_t^j$ with
\begin{equation*}
\begin{aligned}
 R_t^j:=\ &|g(t,Y_t^j,Z_t^j)-g(t,Y_t^j,Z_t^{j-1})|\\
 \le\ &2k_t+C\big(h_t+|Y_t^j|+|Z_t^j|\big)^\alpha +C\big(h_t+|Y_t^j|+|Z_t^{j-1}|\big)^\alpha\\
 \le\ &2k_t+2Ch_t^\alpha+2C|Y_t^j|^\alpha+C|Z_t^j|^\alpha+C|Z_t^{j-1}|^\alpha.
\end{aligned}
\end{equation*}
Furthermore, $R^j\in \mathbb{L}^p(r,s;\mathbb{R})$. Indeed, using Minkowski's inequality, H$\mathrm{\ddot{o}}$lder's inequality and $\alpha p<1$, we have
\begin{equation}\label{eq:holder}
\begin{aligned}
 \|R^j\|_{\mathbb{L}^p(r,s)}\le\ &2\|k\|_{\mathbb{L}^p(r,s)}+2C\|h^\alpha\|_{\mathbb{L}^p(r,s)} +2C\||Y^j|^\alpha\|_{\mathbb{L}^p(r,s)}
 +C\||Z^j|^\alpha\|_{\mathbb{L}^p(r,s)}\\
 &+C\||Z^{j-1}|^\alpha\|_{\mathbb{L}^p(r,s)}\\
 \le\ &2\int_r^sk_tdt+2C\delta^{1-\alpha}\mathbb{E}\Big[\Big(\int_r^sh_tdt\Big)^{\alpha p}\Big]^{\frac{1}{p}}+2C\delta\mathbb{E}\Big[\sup_{t\in [r,s]}|Y_t^j|^{\alpha p}\Big]^{\frac{1}{p}}\\
 &+C\delta^{1-\frac{\alpha}{2}}\mathbb{E}\Big[\Big(\int_r^s|Z^j_t|^2dt\Big)^{\frac{\alpha p}{2}}\Big]^{\frac{1}{p}}+C\delta^{1-\frac{\alpha}{2}}\mathbb{E}\Big[\Big(\int_r^s|Z^{j-1}_t|^2dt\Big)^{\frac{\alpha p}{2}}\Big]^{\frac{1}{p}}<+\infty.
\end{aligned}
\end{equation}
Hence, $R^j\in \mathbb{L}^p(r,s;\mathbb{R})$. Since the process $\Delta Y^j$ is of class $(D)$ and $\int_r^sl_tdt\le B_0$, from Lemma \ref{lem:pDiff} we know that
\begin{equation}\label{eq:aj}
\begin{aligned}
 a_j:=\|\Delta Y^j\|_{\mathbb{S}^p(r,s)}+\|\Delta Z^j\|_{\mathbb{H}^p(r,s)}+\|\Delta U^j\|_{\mathbb{J}_N^p(r,s)}\le C_{p,B_0}\|R^j\|_{\mathbb{L}^p(r,s)}<+\infty,
\end{aligned}
\end{equation}
where $C_{p,B_0}$ is independent of $r$ and $s$.   For $j\ge2$, using assumption (A1), we obtain $R_t^j\le L|\Delta Z_t^{j-1}|,\ t\in[r,s]$. Thus
$$
 \|R^j\|_{\mathbb L^p(r,s)}\le L\|\Delta Z^{j-1}\|_{\mathbb{L}^p(r,s)} \le L\sqrt\delta\|\Delta Z^{j-1}\|_{\mathbb{H}^p(r,s)}.
$$
Combining this with inequality \eqref{eq:aj}, we have
\begin{equation}\label{eq:geom}
\begin{aligned}
a_j\le C_{p,B_0}L\sqrt\delta\|\Delta Z^{j-1}\|_{\mathbb{H}^p(r,s)}\le C_{p,B_0}L\sqrt\delta a_{j-1},\ \ \  j\ge2.
\end{aligned}
\end{equation}
We choose $\delta>0$ such that $C_{p,B_0}L\sqrt\delta\le\frac{1}{2}$, so that $ \sum_{j=1}^\infty a_j<+\infty$.

Step 2: The equation \eqref{eq:3.1} has a unique $L^1$ solution.  By the completeness of the three Banach spaces, we deduce that the sequence $\{(\sum_{j=1}^n\Delta Y^j,\sum_{j=1}^n\Delta Z^j,\sum_{j=1}^n\Delta U^j)\}_{n>1}$ converges to a triple $(\widehat{Y},\widehat{Z},\widehat{U})$ in $\mathbb{S}^p(r,s; \mathbb{R})\times \mathbb{H}^p(r,s; \mathbb{R}^d)\times \mathbb{J}^p_N(r,s; \mathbb{R})$. We define
$$(Y,Z,U):=(Y^1,Z^1,U^1)+(\widehat{Y},\widehat{Z},\widehat{U}).$$
Then  for all $ n\ge1$, we have
\begin{equation}\label{eq:tail}
\begin{aligned}
 \|Y-Y^n\|_{\mathbb{S}^p(r,s)}+ \|Z-Z^n\|_{\mathbb{H}^p(r,s)}+ \|U-U^n\|_{\mathbb{J}_N^p(r,s)}\le\sum_{j=n}^{\infty}a_j\le 2^{2-n}a_1.
\end{aligned}
\end{equation}
In particular, $Y$ belongs to the class $(D)$, because $Y^1$ belongs to the class $(D)$ and then $Y-Y^1\in \mathbb{S}^p(r,s; \mathbb{R})$ with $p>1$. Furthermore, $Z\in \mathbb{H}^2_{loc}(r,s; \mathbb{R}^d)$ and $U\in \mathbb{G}^N_{loc}(r,s; \mathbb{R})$, since these properties hold for the first iteration and the corresponding correction terms belong to $\mathbb{H}^p(r,s; \mathbb{R}^d)$ and $\mathbb{J}^p_N(r,s; \mathbb{R})$. For $t\in[r,s]$, we define $ M_t:=\int_r^tZ_vdW_v+\int_r^t\int_{E}U_v(e)\tilde{N}(dv,de)$, and $ M_t^n:=\int_r^tZ_v^ndW_v+\int_r^t\int_{E}U_v^n(e)\tilde{N}(dv,de)$. By  BDG's inequality, we get
$$
 \|M-M^n\|_{\mathbb{S}^p(r,s)}\le C_p\big(\|Z-Z^n\|_{\mathbb{H}^p(r,s)}+ \|U-U^n\|_{\mathbb{J}_N^p(r,s)}\big)\rightarrow0.
$$
The correction term $M-M^1$ is an $L^p$ martingale, so $M$ is uniformly integrable.
Using assumption (A1) and the preceding convergence, we get
\begin{equation*}
\begin{aligned}
 \mathbb{E}\Big[\int_r^s|g(t,Y_t^{n+1},Z_t^n)-g(t,Y_t,Z_t)| dt\Big]
 \le\ &\int_r^sl_t\mathbb{E}[|Y_t^{n+1}-Y_t|]dt+L\mathbb{E}\Big[\int_r^s|Z_t^n-Z_t|dt\Big]\\
 \le\ & B_0\|Y^{n+1}-Y\|_{\mathbb{S}^p(r,s)}+L\sqrt\delta\|Z^n-Z\|_{\mathbb{H}^p(r,s)}\rightarrow0.
\end{aligned}
\end{equation*}
Taking $n=1$ in this estimate and using the estimate from Step 1, we obtain $\mathbb{E}[\int_r^s|g(t,Y_t,Z_t)|dt]<\infty$. By the preceding convergence, we can choose a common subsequence, still indexed by $n$, such that $\int_r^s|g(v,Y_v^{n+1},Z_v^n)-g(v,Y_v,Z_v)|dv\rightarrow 0\ \mbox{a.s.},$  and both $Y^{n+1}\to Y$ and $M^{n+1}\to M$ uniformly on $[r,s]$, $\mathbb P$-a.s.  By taking the limit as $n\rightarrow +\infty$ in \eqref{eq:Picard}, we have
$$
 Y_t=\eta+\int_t^sg(v,Y_v,Z_v)dv-(M_s-M_t),\ \ \ t\in[r,s].
$$
Therefore, the triple $(Y,Z,U)$ is a solution to equation \eqref{eq:3.1} on $[r,s]$. Applying Lemma \ref{lem:frac} on $[r,s]$, we obtain $(Y,Z,U)\in\mathbb{S}^\beta(r,s;\mathbb{R})\times\mathbb{H}^\beta(r,s;\mathbb{R}^d)\times\mathbb{J}_N^\beta(r,s;\mathbb{R})$ for every $\beta\in (0,1)$. Thus,   $(Y,Z,U)$ is an $L^1$ solution.

To prove uniqueness, we let $(Y,Z,U)$ and $(\tilde{Y},\tilde{Z},\tilde{U})$ be two $L^1$ solutions of BSDEJs $(\eta,g)$. For all $t\in[r,s]$, we denote  $\Delta Y_t:=Y_t-\tilde{Y}_t,\ \Delta Z_t:=Z_t-\tilde{Z}_t,\ \Delta U_t:=U_t-\tilde{U}_t,\ \Delta f_t=g(t,Y_t,Z_t)-g(t,\tilde{Y}_t,\tilde{Z}_t)$. Then for all $t\in[r,s]$, we have $|\Delta f_t|\le l_t|\Delta Y_t|+\tilde R_t$, where
$$
 \tilde{R}_t:=|g(t,\tilde{Y}_t,Z_t)-g(t,\tilde{Y}_t,\tilde{Z}_t)|
 \le2k_t+2C(h_t^\alpha+|\tilde{Y}_t|^\alpha)
       +C(|Z_t|^\alpha+|\tilde{Z}_t|^\alpha).
$$
Similar to the calculation in \eqref{eq:holder}, we obtain $\tilde{R}\in \mathbb{L}^p(r,s;\mathbb{R})$. Moreover, Lemma \ref{lem:pDiff} proves that $(\Delta Y,\Delta Z,\Delta U)\in \mathbb{S}^p(r,s;\mathbb{R})\times\mathbb{H}^p(r,s;\mathbb{R}^d)\times \mathbb{J}_N^p(r,s;\mathbb{R})$. Using the sharper bound $\tilde{R}_t\le L|\Delta Z_t|$, we further obtain
$$
 \|\Delta Y\|_{\mathbb{S}^p(r,s)}+\|\Delta Z\|_{\mathbb{H}^p(r,s)}+\|\Delta U\|_{\mathbb{J}_N^p(r,s)}
 \le C_{p,B_0}L\sqrt\delta\|\Delta Z\|_{\mathbb{H}^p(r,s)}
 \le\tfrac12\|\Delta Z\|_{\mathbb{H}^p(r,s)}.
$$
Hence, the solution is unique on $[r,s]$.

Step 3: A solution on the entire interval $[0,T]$. We can choose a finite partition such that the length of each subinterval is at most $\delta$. Starting from the terminal value  $\xi$, we solve backward on subintervals and then piece together these solutions. Each new terminal value is integrable. Finite concatenation preserves class $(D)$ and the integrability of  the drift, and the stochastic integrands  are joined on the intervals $(t_{i-1},t_i]$. This gives a global $L^1$ solution, and the moment estimates stated in Lemma  \ref{lem:frac} follow. Uniqueness is obtained by applying the local uniqueness result in Step 2 successively  backward on the same partition. This completes the proof.
\end{proof}
The following example shows that even when the generator is identically zero, the integrability of the terminal value does not guarantee the first order integrability of the jump integrand with respect to the compensator.
\begin{example}\label{ex3.2}
\normalfont
Let $T=1,\ \lambda=\delta_1$ and $g=0$. We define $N_t:=N((0,t]\times \{1\})$ and $\xi:=f(N_1)$, where
$$f(0)=f(1)=0,\ \ \ \ f(n)=(n-2)!,\ n\ge 2.$$
Since $(N_t)_{t\ge 0}$ is a Poisson process with unit intensity, we have
$$\mathbb{E}[\xi]=\mathbb{E}[f(N_1)]=e^{-1}\sum_{n=2}^{\infty}\frac{1}{n(n-1)}=e^{-1},\ \ \ \mathbb{E}[N_1 \xi]=e^{-1}\sum_{n=2}^{\infty}\frac{1}{n-1}=+\infty.$$
By Lemma \ref{lem:yLip}, the BSDEJ $(\xi,0)$ has a unique $L^1$ solution $(Y,Z,U)$ with $Y_t=\mathbb{E}_t[\xi]\ge 0$. Let $\tau_n$ denote the $n$-th jump time of $N$. As $Y$ is a uniformly integrable martingale, the optional sampling theorem and Tonelli's theorem yield
$$\mathbb{E}\Big[\int_0^1Y_tdN_t\Big]=\sum_{n=1}^{\infty}\mathbb{E}[Y_{\tau_n\wedge 1}\textbf{1}_{\{\tau_n\le 1\}}]=\sum_{n=1}^{\infty}\mathbb{E}[\xi\textbf{1}_{\{\tau_n\le 1\}}]=\mathbb{E}[N_1 \xi]=+\infty.$$
Because $Y_-$ is nonnegative and predictable, the compensation formula and $Y_t=\mathbb{E}_t[\xi]$ give
$$\mathbb{E}\Big[\int_0^1Y_{t-}dN_t\Big]=\mathbb{E}\Big[\int_0^1Y_{t-}dt\Big]=\mathbb{E}\Big[\int_0^1Y_{t}dt\Big]=\mathbb{E}[\xi]<+\infty.$$
At each jump time of $N$, we have $\Delta Y_t=U_t(1)$. Applying the compensation formula again, we obtain
$$\mathbb{E}\Big[\int_0^1\int_E|U_t(e)|\lambda(de)dt\Big]=\mathbb{E}\Big[\int_0^1|U_t(1)|dN_t\Big]\ge \mathbb{E}\Big[\int_0^1Y_tdN_t\Big]-\mathbb{E}\Big[\int_0^1Y_{t-}dN_t\Big]=+\infty.$$
Thus, $U\in \mathbb{J}_N^\beta(0,1;\mathbb{R})$ for every $\beta\in(0,1)$, while
$$\mathbb{E}\Big[\int_0^1\int_E|U_t(e)|\lambda(de)dt\Big]=+\infty.$$
\end{example}

\subsection{The well-posedness under the Osgood condition}
In this subsection, we relax the Lipschitz condition in $y$ to a two-sided Osgood condition. First, we construct a sequence of Lipschitz approximations to the generator and apply Theorem \ref{prop:Lip} to each approximating equation. Next, we employ the Girsanov transformation and Bihari's inequality to estimate the differences between the approximate solutions. Then, we obtain an $L^1$ solution of equation \eqref{eq:3.1} by taking the limit. Finally, we   prove the uniqueness.

Let $\xi: \Omega \rightarrow \mathbb{R}$  be $\mathcal{F}_T$-measurable, and let  $g:=g(\omega,t,y,z):\Omega \times[0,T]\times \mathbb{R}\times\mathbb{R}^d \rightarrow \mathbb{R}$  be $\mathcal{P}^0\otimes \mathcal{B}(\mathbb{R}^{1+d})$-measurable. We make the following assumptions.\\
$\mathrm{(H1)}$ There exist  a  nonnegative function $a:[0,T]\rightarrow [0,+\infty)$ with $A:=\int_0^Ta_sd s<+\infty$, and a continuous nondecreasing concave  function $\rho:[0,+\infty)\rightarrow[0,+\infty)$ with $\rho(0)=0,\ \rho(u)>0,\ u>0$ and $\int_{0+}\frac{1}{\rho(u)}d u=+\infty$ such that, for all $t\in [0,T],\ y,\ \bar{y}\in \mathbb{R},$ and $ z\in \mathbb{R}^d$,
$$|g(t,y,z)-g(t,\bar{y},z)|\le a_t\rho(|y-\bar{y}|),\ \ \ d\mathbb{P}\times dt\mbox{-a.e.}$$
$\mathrm{(H2)}$ There exists a constant $L\ge0$ such that, for all $t\in [0,T],\ y\in \mathbb{R},$ and $ z,\ \bar{z}\in \mathbb{R}^d,$
$$|g(t,y,z)-g(t,y,\bar{z})|\le L|z-\bar{z}|,\ \ \ d\mathbb{P}\times dt\mbox{-a.e.}$$
$\mathrm{(H3)}$ There exist constants $C>0,\ \alpha\in(0,1)$, a  nonnegative integrable function $k:[0,T]\rightarrow [0,+\infty)$ and a nonnegative  process $h\in \mathbb{L}^1(0,T;\mathbb{R})$ such that,  for all $t\in [0,T],\ y\in \mathbb{R},$ and $ z\in \mathbb{R}^d$,
$$|g(t,y,z)-g(t,y,0)|\le k_t+C(h_t+|y|+|z|)^\alpha,\ \ \ d\mathbb{P}\times dt\mbox{-a.e.}$$
 $\mathrm{(H4)}$ $\xi\in L^1_{\mathcal{F}_T}(\Omega;\mathbb{R})$ and $\mathbb{E}[\int_0^T|g(t,0,0)|d t]<+\infty$.
\begin{remark}\label{re3.1}
\normalfont
Under either  (A1)-(A3) or (H1)-(H4), for any $L^1$ solution $(Y,Z,U)$, the integrability and growth conditions on $g$, together with $Y$ being of class $(D)$ and $Z\in \mathbb{H}^\alpha(0,T;\mathbb{R}^d)$, imply that $\mathbb{E}[\int_0^T|g(t, Y_t,Z_t)|dt]<+\infty$.
\end{remark}
\begin{example}\label{ex3.3}
\normalfont
For all $t\in [0,T],\ y\in \mathbb{R},$ and $ z\in \mathbb{R}^d,$ consider the following generator
$$g(t,y,z)=\frac{1}{1+t^2}\rho(|y|)+(1+|z|)^{\frac{1}{2}},$$
where $\rho(u):=u\ln(1+u^{-1})$ for $u>0$ and $\rho(0):=0$. It is easy to verify that $\rho$ is continuous, increasing and concave. As $\rho(0)=0$, we have
$\big|\rho(|y|)-\rho(|y'|)\big|\le \rho(|y-y'|).$
Moreover, since $\rho(u)\sim u\ln(1/u)$ as $u\downarrow 0$, we obtain $\int_{0+}\frac{du}{\rho(u)}=+\infty$.
Then the generator $g$ satisfies assumptions  (H1)-(H3) with $a_t=(1+t^2)^{-1},\ L=\frac{1}{2},\ C=1,\ k\equiv0,\  h\equiv1$ and $\alpha=\frac{1}{2}$. Since $g(t,0,0)=1$, (H4) holds for every $\xi\in L^1_{\mathcal{F}_T}(\Omega;\mathbb{R})$. Note that $g$ is not Lipschitz continuous in $y$, since $\rho(u)/u\rightarrow+\infty$ as $u\downarrow 0$.
\end{example}
In order to use Theorem \ref{prop:Lip}, we now construct a sequence of approximate generators $\{g_n\}_{n\ge 1}$, which are Lipschitz in $y$.

Let $K:=\rho(1)$. By the concavity of  $\rho$, we know that $\rho(x)\le K(1+x)$ for $ x\ge 0$. Without loss of generality,\ we take $a$ to be a finite nonnegative Borel function.  For integers $n>K$, we define
\begin{equation}\label{eq:approx}
\begin{gathered}
 \delta_n:=\sup_{x\ge0}\{\rho(x)-nx\}^+,\ \ \
 g_n(t,y,z):=\inf_{q\in\mathbb{Q}}\{g(t,q,z)+n(1+a_t)|y-q|\}.
\end{gathered}
\end{equation}
 Then $ 0\le\delta_n\le K$ and $\delta_n\downarrow0$.  Indeed, for $n>K$ and $ x\ge 0$, we have
$$\rho(x)-nx\le K+(K-n)x\le K.$$
Hence $ 0\le\delta_n\le K$.  By the definition of $\delta_n$, we know that  $\delta_n$ is nonincreasing in $n$. Next, we prove that $\delta_n\rightarrow  0$. Fix $\varepsilon>0$. By continuity of $\rho$ at 0, we can choose $\eta>0$ such that $\rho(\eta)<\varepsilon$. For $ x\in[0,\eta]$, by monotonicity of $\rho$, we get $\rho(x)-nx\le\rho(x)\le\rho(\eta)<\varepsilon.$ For $x>\eta$,  $ \rho(x)-nx\le K+(K-n)x\le K+(K-n)\eta\le 0$ for all sufficiently large $n$. Thus $\delta_n\le\varepsilon$ for all sufficiently large $n$.  By the arbitrariness of $\varepsilon$, it follows that $\delta_n\downarrow0$.

Next, we state the basic properties of the approximate generator $g_n$, and use Theorem \ref{prop:Lip} to obtain the well-posedness of the $L^1$ solution for the corresponding approximate equation.
\begin{lemma}\label{lem:approx}
For every integer $n>K$, the function $g_n:\Omega\times [0,T]\times \mathbb{R}^{1+d}\rightarrow \mathbb{R}$ is $\mathcal{P}^0\otimes \mathcal{B}(\mathbb{R}^{1+d})$-measurable and nondecreasing in $n$. Moreover, for $d\mathbb{P}\times dt\mbox{-a.e.}\ (\omega,t)$ and for all $ y,\ y'\in \mathbb{R}$ and $z,\ z'\in \mathbb{R}^{d}$, we have
\begin{align}
 |g_n(t,y,z)-g_n(t,y',z')|&\le n(1+a_t)|y-y'|+L|z-z'|,\label{eq:approxLip}\\
 0\le g(t,y,z)-g_n(t,y,z)&\le a_t\delta_n,\label{eq:approxError}\\
 |g_n(t,y,z)-g_n(t,y,0)|&\le k_t+2a_t\delta_n+C(h_t+|y|+|z|)^\alpha.\label{eq:approxSub}
\end{align}
Hence, for every $\xi\in L^1_{\mathcal F_T}(\Omega;\mathbb R)$,  the BSDEJ $(\xi,g_n)$ has a unique $L^1$ solution $(Y^n,Z^n,U^n)$.
\end{lemma}
\begin{proof}
We first prove inequality \eqref{eq:approxError}. For $q\in\mathbb{Q}$, using assumption (H1) and the definition of $\delta_n$, we obtain
\begin{equation*}
\begin{aligned}
 g(t,q,z)+n(1+a_t)|y-q|\ge\ & g(t,y,z)-a_t\rho(|y-q|)+n(1+a_t)|y-q|\\
 =\ &g(t,y,z)+n|y-q|-a_t\{\rho(|y-q|)-n|y-q|\}\\
 \ge\ & g(t,y,z)-a_t\delta_n.
\end{aligned}
\end{equation*}
Taking the infimum over $q$, we know that $g_n(t,y,z)\ge g(t,y,z)-a_t\delta_n>-\infty$. On the other hand, we can choose rational numbers $q_j\rightarrow y$. By the continuity of $g(t,\cdot,z)$, we get
$$ g_n(t,y,z)\le\lim_{j\rightarrow\infty}\{g(t,q_j,z)+n(1+a_t)|y-q_j|\}=g(t,y,z).$$
Thus $0\le g(t,y,z)-g_n(t,y,z)\le a_t\delta_n.$

In particular,\ $g_n$ is finite. The joint measurability of $g_n$ follows from the countable infimum in \eqref{eq:approx}. It is obvious that $g_n$ is nondecreasing in $n$. We now prove inequality \eqref{eq:approxLip}.  For all  $ q\in\mathbb{Q}$, by the triangle inequality, we have
\begin{equation*}
\begin{aligned}
 g(t,q,z)+n(1+a_t)|y-q| \le g(t,q,z)+n(1+a_t)|y'-q|+n(1+a_t)|y-y'|.
\end{aligned}
\end{equation*}
Taking the infimum over $q$ yields $g_n(t,y,z)\le g_n(t,y',z)+n(1+a_t)|y-y'|$. Interchanging $y$ and $ y'$, we obtain
$$|g_n(t,y,z)-g_n(t,y',z)|\le n(1+a_t)|y-y'|.$$
Similarly, by assumption (H2), for all  $ q\in\mathbb{Q}$, we have
$$g(t,q,z)+n(1+a_t)|y-q|\le g(t,q,z')+n(1+a_t)|y-q|+L|z-z'|.$$
Taking the infimum over $q$ and  interchanging $z$ and $ z'$, we get
$$|g_n(t,y,z)-g_n(t,y,z')|\le L|z-z'|.$$
This proves \eqref{eq:approxLip}.

Next, we prove inequality \eqref{eq:approxSub}. From inequality \eqref{eq:approxError} and assumption (H3), we have
\begin{equation*}
\begin{aligned}
 |g_n(t,y,z)-g_n(t,y,0)|
 \le\ &|g_n(t,y,z)-g(t,y,z)|+|g(t,y,z)-g(t,y,0)| +|g(t,y,0)-g_n(t,y,0)|\\
 \le\ &k_t+2a_t\delta_n+C(h_t+|y|+|z|)^\alpha.
\end{aligned}
\end{equation*}
Hence, inequality \eqref{eq:approxSub} holds.

 Finally, it is clear that $g_n$ satisfies the assumptions of Theorem  \ref{prop:Lip}, where $l_t^n:=n(1+a_t)$ and $ k_t^n:=k_t+2a_t\delta_n$. Since $|g_n(t,0,0)|\le|g(t,0,0)|+a_t\delta_n,$ we have
$$\mathbb{E}\Big[\int_0^T|g_n(t,0,0)|dt\Big]\le\mathbb{E}\Big[\int_0^T|g(t,0,0)|dt\Big]+A\delta_n<+\infty.$$
Thus, from Theorem \ref{prop:Lip}   we know that the BSDEJ $(\xi,g_n)$ admits a unique $L^1$ solution  $(Y^n,Z^n,U^n)$. 
  This completes the proof.
\end{proof}
For integers $n,\ m>K$, let $(Y^n,Z^n,U^n)$ and  $(Y^m,Z^m,U^m)$ be  the $ L^1$ solutions associated with BSDEJs $(\xi,g_n)$ and $(\xi,g_m)$,  respectively. For $t\in[0,T]$, we define $$\Delta Y_t:=Y^n_t-Y^m_t,\ \ \ \ \Delta Z_t:=Z^n_t-Z^m_t,\ \ \ \ \Delta U_t:=U_t^n-U_t^m, $$
 $$f_t:=g_n(t,Y_t^n,Z_t^n)-g_m(t,Y_t^m,Z_t^m),\ \ \ Q_t:=\int_0^t\Delta Z_sdW_s+\int_0^t\int_{E}\Delta U_s(e)\tilde{N}(ds,de).$$
Then $\Delta Y$ is of class $(D)$, $Q$ is a local martingale, and
\begin{equation}\label{eq:diffEq}
\begin{aligned}
 \Delta Y_t=\int_t^Tf_sds-(Q_T-Q_t),\ \ \ t\in[0,T].
\end{aligned}
\end{equation}
\begin{lemma}\label{lem:boost}
Fix $1<p<\min\big(2,\frac{1}{\alpha}\big)$. For $n,\ m>K$, we have $ \Delta Y\in \mathbb{S}^p(0,T;\mathbb{R})$.
\end{lemma}
\begin{proof}
  By inequality \eqref{eq:approxError}, assumptions (H1) and (H3), for $s\in[0,T]$, we get
\begin{equation}\label{eq:coarse}
\begin{aligned}
|f_s|\le\ &|g_n(s,Y_s^n,Z_s^n)-g(s,Y_s^n,Z_s^n)|+|g(s,Y_s^n,Z_s^n)-g(s,Y_s^m,Z_s^n)|\\
 &+|g(s,Y_s^m,Z_s^n)-g(s,Y_s^m,Z_s^m)|+|g(s,Y_s^m,Z_s^m)-g_m(s,Y_s^m,Z_s^m)|\\
 \le\ &a_s(\delta_n+\delta_m)+a_s\rho(|\Delta Y_s|)+2k_s+C(h_s+|Y_s^m|+|Z_s^n|)^\alpha+C(h_s+|Y_s^m|+|Z_s^m|)^\alpha\\
 =:\ &a_s\rho(|\Delta Y_s|)+a_s\varepsilon+R_s,
\end{aligned}
\end{equation}
where $\varepsilon=\delta_n+\delta_m$. Since $k$ is deterministic and integrable, an argument similar to that in \eqref{eq:holder} yields $R\in \mathbb{L}^p(0,T;\mathbb{R})$. As $\rho(x)\le K(1+x)$, \eqref{eq:coarse} implies that
$$ \mathrm{sgn}(\Delta Y_s)f_s\le |f_s|\le Ka_s|\Delta Y_s|+r_s,\ \ \ s\in[0,T]$$
where $r_s:=Ka_s+a_s\varepsilon+R_s\ge0$. Furthermore, we obtain $r\in \mathbb{L}^p(0,T;\mathbb{R})$.
Because $\Delta Y$ belongs to the class $(D)$ and $r\in \mathbb{L}^p(0,T;\mathbb{R})$, the above bound implies that $f\in \mathbb{L}^1(0,T;\mathbb{R})$. Applying Lemma \ref{lem:tanaka}, we obtain
$$ \|\Delta Y\|_{\mathbb{S}^p(0,T)}\le e^{KA}\frac p{p-1} \|r\|_{\mathbb{L}^p(0,T)}\le e^{KA}\frac p{p-1}\big(KA+A\varepsilon+ \|R\|_{\mathbb{L}^p(0,T)}\big)<+\infty.$$
This completes the proof.
\end{proof}
\begin{lemma}\label{lem:girsanov}
Let $\varepsilon:=\delta_n+\delta_m$. Then there exists a probability measure  $\mathbb{Q}^{n,m}$ equivalent to $\mathbb{P}$ such that, for all $ t\in[0,T]$,
\begin{equation*}
\begin{aligned}
 \Delta Y_t=\int_t^T\widehat f_sds-(\widehat Q_T-\widehat Q_t),
 \end{aligned}
\end{equation*}
and $|\widehat f_t|\le a_t\rho(|\Delta Y_t|)+a_t\varepsilon,\ d\mathbb{P}\times dt\mbox{-a.e.}$ Moreover, under measure $\mathbb{Q}^{n,m}$, $\Delta Y$ belongs to the class $(D)$ and $\widehat{Q}$ is a uniformly integrable martingale with $\widehat{Q}_0=0$.
\end{lemma}
\begin{proof}
We define the process
\begin{equation*}
b_s:=
\left\{
\begin{aligned}
&\frac{g(s,Y_{s-}^m,Z_s^n)-g(s,Y_{s-}^m,Z_s^m)}{|\Delta Z_s|^2}(\Delta Z_s)^\top,\ \ \ \ \Delta Z_s\neq 0,\\
&0,\ \ \ \ \ \ \ \ \ \ \ \ \ \ \ \ \ \ \ \ \ \ \ \ \ \ \ \ \ \ \ \ \ \ \ \ \ \ \  \ \ \ \ \ \ \ \ \ \ \ \ \Delta Z_s= 0.
\end{aligned}
\right.
\end{equation*}
Then $b$ is predictable and, by assumption (H2), we get $|b_s|\le L,\ d\mathbb{P}\times ds\mbox{-a.e.}$ Note that $Y_{s-}^m=Y_{s}^m\ d\mathbb{P}\times ds\mbox{-a.e.}$ Denote
$$\mathcal{E}_t:=\exp\Big(\int_0^tb_s dW_s-\frac12\int_0^t|b_s|^2 ds\Big),\ \ \ d\mathbb{Q}^{n,m}:=\mathcal{E}_Td\mathbb{P}.$$
Since $b$ is bounded,  $\mathcal{E}$ is a strictly positive, uniformly integrable martingale. Thus $\mathbb Q^{n,m}$ is a probability measure equivalent to $\mathbb P$. For any $q>1$, we have
\begin{equation}\label{eq:density}
\begin{aligned}
 \mathbb{E}[\mathcal{E}_T^q]\le\exp\left(\tfrac12q(q-1)L^2T\right)<+\infty.
\end{aligned}
\end{equation}
By Girsanov's theorem, we know that $W_t^{n,m}:=W_t-\int_0^tb_s ds$ is a Brownian motion under $\mathbb{Q}^{n,m}$. Because the density process is continuous, the compensator of $N$ remains $\lambda(de)dt$ under $\mathbb{Q}^{n,m}$. Hence, under  $\mathbb{Q}^{n,m}$, equation \eqref{eq:diffEq} is rewritten as
$$d\Delta Y_t=-\{f_t-b_t\cdot\Delta Z_t\}dt+\Delta Z_tdW_t^{n,m}+\int_E\Delta U_t(e)\tilde{N}(dt,de),\ \ \ t\in[0,T].$$
For all $t\in[0,T]$, we set $\widehat{f}_t:=f_t-b_t\Delta Z_t$ and $ \widehat{Q}_t:=\int_0^t\Delta Z_sdW^{n,m}_s+\int_0^t\int_E\Delta U_s(e)\tilde{N}(ds,de).$ From inequality \eqref{eq:approxError} and assumption (H1), for  $d\mathbb{P}\times dt\mbox{-a.e.}\ (\omega,t)$, we have
\begin{equation*}
\begin{aligned}
 |\widehat{f}_t|\le\ &|g_n(t,Y_t^n,Z_t^n)-g(t,Y_t^n,Z_t^n)|+|g(t,Y_t^n,Z_t^n)-g(t,Y_t^m,Z_t^n)|\\
 &+|g(t,Y_t^m,Z_t^m)-g_m(t,Y_t^m,Z_t^m)|\\
 \le\ &a_t\delta_n+a_t\rho(|\Delta Y_t|)+a_t\delta_m =a_t\rho(|\Delta Y_t|)+a_t\varepsilon.
\end{aligned}
\end{equation*}
Thus we obtain
\begin{equation}\label{eq:transformedAgain}
\begin{aligned}
 \Delta Y_t=\int_t^T\widehat{f}_sds-(\widehat Q_T-\widehat{Q}_t),\ \ \ |\widehat{f}_t|\le a_t\rho(|\Delta Y_t|)+a_t\varepsilon,\ \ \ t\in[0,T].
\end{aligned}
\end{equation}
It remains to verify uniform integrability under $\mathbb Q^{n,m}$. We choose $p$ as in Lemma \ref{lem:boost}, and put $q:=\frac{p}{p-1}$. By H$\mathrm{\ddot{o}}$lder's inequality and estimate \eqref{eq:density}, we get
\begin{equation*}
\begin{aligned}
 \mathbb{E}^{\mathbb{Q}^{n,m}}\Big[\sup_{t\in[0,T]}|\Delta Y_t|\Big]=\mathbb{E}\Big[\mathcal{E}_T\sup_{t\in[0,T]}|\Delta Y_t|\Big]
 \le\mathbb{E}[\mathcal{E}_T^q]^{\frac{1}{q}}\mathbb{E}\Big[\sup_{t\in[0,T]}|\Delta Y_t|^p\Big]^{\frac{1}{p}}<+\infty.
\end{aligned}
\end{equation*}
 Thus $\Delta Y$ is of class $(D)$ under $\mathbb{Q}^{n,m}$. Also, we have
\begin{equation*}
\begin{aligned}
 \mathbb{E}^{\mathbb{Q}^{n,m}}\Big[\int_0^T|\widehat f_s|ds\Big]
 \le\ &\mathbb{E}^{\mathbb{Q}^{n,m}}\Big[\int_0^T\{Ka_s(1+|\Delta Y_s|)+a_s\varepsilon\}ds\Big]\\
 \le\ & KA\Big(1+\mathbb{E}^{\mathbb{Q}^{n,m}}\Big[\sup_{t\in[0,T]}|\Delta Y_t|\Big]\Big)+A\varepsilon<+\infty.
\end{aligned}
\end{equation*}
Applying Lemma \ref{lem:frac} under $\mathbb{Q}^{n,m}$ to \eqref{eq:transformedAgain}, we conclude that $\widehat Q$ is a uniformly integrable martingale. This completes the proof.
\end{proof}
In the following, we provide an estimate for the difference of the approximate solutions via the measure transformation and Bihari's inequality.
\begin{proposition}\label{prop:det}
Let $\varepsilon:=\delta_n+\delta_m,\ d_{n,m}:=A\varepsilon$ and $ r:=v_{d_{n,m}}(0)$. Then
\begin{equation}\label{eq:det}
\begin{aligned}
 |\Delta Y_t|\le v_{d_{n,m}}(t)\le r
 \ \ \ t\in[0,T],\ \ \ \mathbb{P}\text{-a.s.},
\end{aligned}
\end{equation}
and
\begin{equation}\label{eq:L2}
\begin{aligned}
 \mathbb{E}\Big[\int_0^T|\Delta Z_s|^2 d s\Big] +\mathbb{E}\Big[\int_0^T\int_E|\Delta U_s(e)|^2\lambda( d e) d s\Big]\le B(r,\varepsilon),
\end{aligned}
\end{equation}
where $v_\kappa$ is as in Lemma \ref{lem:bihari}, and $ B(r,\varepsilon):=2(1+2L^2T)r^2+4Ar\{\rho(r)+\varepsilon\}.$
\end{proposition}
\begin{proof}
Step 1: We prove  inequality \eqref{eq:det}. We define  $\mathbb{Q}:=\mathbb{Q}^{n,m}$. Taking the conditional expectation  $\mathbb{E}_t^\mathbb{Q}[\cdot]$ in \eqref{eq:transformedAgain}, we have
\begin{equation}\label{eq:condbihari}
\begin{aligned}
 |\Delta Y_t|\le\  \mathbb{E}^\mathbb{Q}_t\Big[\int_t^T(a_s\rho(|\Delta Y_s|)+a_s\varepsilon) d s\Big]
 \le\  \mathbb{E}^\mathbb{Q}_t\Big[\int_t^Ta_s\rho(|\Delta Y_s|) d s+d_{n,m}\Big].
\end{aligned}
\end{equation}
 Fix $t\in[0,T]$ and  $B\in\mathcal{F}_t$ with $\mathbb{Q}(B)>0$. For all $\theta\in[t,T]$, define
$$ m_B(\theta):=\frac{\mathbb{E}^\mathbb{Q}[\textbf{1}_B|\Delta Y_\theta|]}{\mathbb{Q}(B)}.$$
Then the function $m_B$ is  nonnegative,  measurable and $ 0\le m_B(\theta)\le\frac{\mathbb{E}^\mathbb{Q}[ \sup_{t\in[0,T]}|\Delta Y_t|]}{\mathbb{Q}(B)}<+\infty.$ Applying inequality \eqref{eq:condbihari} and Jensen's inequality for concave function  $\rho$, for all $\theta\in[t,T]$, we have
\begin{equation*}
\begin{aligned}
 m_B(\theta)&\le d_{n,m}+\int_\theta^Ta_s\frac{\mathbb{E}^\mathbb{Q}[\textbf{1}_B\rho(|\Delta Y_s|)]}{\mathbb{Q}(B)} d s\\
 &\le d_{n,m}+\int_\theta^Ta_s\rho\Big(\frac{\mathbb{E}^\mathbb{Q}[\textbf{1}_B|\Delta Y_s|]}{\mathbb{Q}(B)}\Big) d s
 =d_{n,m}+\int_\theta^Ta_s\rho(m_B(s))d s.
\end{aligned}
\end{equation*}
By Lemma \ref{lem:bihari}, we have  $m_B(\theta)\le  v_{d_{n,m}}(\theta)$ for $\theta\in[t,T]$. In particular,
$$ \mathbb{E}^\mathbb{Q}[\textbf{1}_B|\Delta Y_t|]\le v_{d_{n,m}}(t)\mathbb{Q}(B),\ \ \  B\in \mathcal{F}_t.$$
As $B$ is arbitrary, for each fixed $t\in[0,T],$ we obtain $|\Delta Y_t|\le v_{d_{n,m}}(t),\ \mathbb{Q}\mbox{-a.s.}$  By the right continuity of $\Delta Y$, the continuity of $v_{d_{n,m}}$ and the equivalence of  $\mathbb{Q}$ and $\mathbb{P}$,  inequality \eqref{eq:det} follows.

Step 2: We prove estimate \eqref{eq:L2}. If $r=0$, from  inequality \eqref{eq:det} we know that $\Delta Y=0$. According to equation \eqref{eq:diffEq}, we get $Q_t=\int_0^tf_s d s,\ t\in[0,T]$. Thus $Q$  is a continuous local martingale and has finite variation, so $Q=0$, and
$$
 0=[Q]_T=\int_0^T|\Delta Z_s|^2 d s+\int_0^T\int_{ E}|\Delta U_s(e)|^2N( d s,  de),
$$
which implies that the left-hand side of inequality \eqref{eq:L2} is zero, which equals  $B(0,\varepsilon)$.

 Now, we suppose that  $r>0$. For $j\ge1$, we define the stopping time
$$
 \tau_j:=\inf\Big\{t\in[0,T]:\int_0^t|\Delta Z_s|^2 d s\ge j\Big\}\wedge T.
$$
Applying It$\mathrm{\hat{o}}$'s formula to $|\Delta Y_s|^2$ on $[0,\tau_j]$ yields
\begin{equation}\label{eq:Ito2}
\begin{aligned}
 |\Delta Y_{\tau_j}|^2=\ &|\Delta Y_0|^2-2\int_0^{\tau_j}\Delta Y_{s}f_sd s+2\int_0^{\tau_j}\Delta Y_{s-}\Delta Z_sd W_s+\int_0^{\tau_j}|\Delta Z_s|^2d s\\
 &+2\int_0^{\tau_j}\int_{E}\Delta Y_{s-}\Delta U_s(e)\tilde{N}(d s,d e)+\int_0^{\tau_j}\int_{ E}|\Delta U_s(e)|^2N(d s,d e).
\end{aligned}
\end{equation}
Then $\int_0^{\cdot\wedge\tau_j}\Delta Y_{s-}dQ_s$ is a square integrable martingale. Indeed, by assumptions (H1)-(H2) and inequality \eqref{eq:approxError}, for $s\in[0,T]$, we have
\begin{equation*}
\begin{aligned}
 |f_s|\le\ &|g_n(s,Y_s^n,Z_s^n)-g(s,Y_s^n,Z_s^n)|+|g(s,Y_s^n,Z_s^n)-g(s,Y_s^m,Z_s^n)|\\
 &+|g(s,Y_s^m,Z_s^n)-g(s,Y_s^m,Z_s^m)| +|g(s,Y_s^m,Z_s^m)-g_m(s,Y_s^m,Z_s^m)|\\
 \le\ &a_s\varepsilon+a_s\rho(|\Delta Y_s|)+L|\Delta Z_s|.
\end{aligned}
\end{equation*}
By \eqref{eq:det} and the monotonicity of $\rho$, we obtain
\begin{equation}\label{eq:driftBound}
\begin{aligned}
 |f_s|\le a_s\{\rho(r)+\varepsilon\}+L|\Delta Z_s|,\ \ \ d\mathbb{P}\times ds\mbox{-a.e.}
 \end{aligned}
\end{equation}
From $Q_t=\Delta Y_t-\Delta Y_0+\int_0^tf_sd s$ for $t\in[0,T]$, inequality \eqref{eq:det}, and Cauchy-Schwarz inequality, we have
\begin{equation*}
\begin{aligned}
 \sup_{t\in[0,T]}|Q_{t\wedge\tau_j}|\le2r+A\{\rho(r)+\varepsilon\}+L\int_0^{\tau_j}|\Delta Z_s|d s
 \le2r+A\{\rho(r)+\varepsilon\}+L\sqrt{Tj}.
\end{aligned}
\end{equation*}
Therefore, $Q_{\cdot\wedge\tau_j}$ is a bounded  martingale and $\int_0^{\cdot\wedge\tau_j}\Delta Y_{s-}dQ_s$ is a square integrable martingale.  Taking the expectation $\mathbb{E}[\cdot]$ in equation \eqref{eq:Ito2}, and using estimates \eqref{eq:det} and \eqref{eq:driftBound}, we obtain
\begin{equation*}
\begin{aligned}
 &\mathbb{E}\Big[\int_0^{\tau_j}|\Delta Z_s|^2d s\Big]+\mathbb{E}\Big[\int_0^{\tau_j}\int_{ E}|\Delta U_s(e)|^2N(d s,d e)\Big]\\
 =\ &\mathbb{E}\big[|\Delta Y_{\tau_j}|^2\big]-\mathbb{E}\big[|\Delta Y_0|^2\big]+2\mathbb{E}\Big[\int_0^{\tau_j}\Delta Y_{s}f_sd s\Big]\\
 \le\  &r^2+2r\mathbb{E}\Big[\int_0^{\tau_j}|f_s|d s\Big]
 \le\  r^2+2Ar\{\rho(r)+\varepsilon\} +2Lr\mathbb{E}\Big[\int_0^{\tau_j}|\Delta Z_s|d s\Big].
\end{aligned}
\end{equation*}
Applying Young's inequality $2Lr|z|\le\frac12|z|^2+2L^2r^2$, we have
\begin{equation*}
\begin{aligned}
&\mathbb{E}\Big[\int_0^{\tau_j}|\Delta Z_s|^2d s\Big] +\mathbb{E}\Big[\int_0^{\tau_j}\int_E|\Delta U_s(e)|^2N(d s,d e)\Big]\\
 \le\ &2(1+2L^2T)r^2+4Ar\{\rho(r)+\varepsilon\}=:B(r,\varepsilon).
\end{aligned}
\end{equation*}
Letting $j\to\infty$ and using the monotone convergence theorem,  we obtain
$$
 \mathbb{E}\Big[\int_0^{T}|\Delta Z_s|^2d s\Big] +\mathbb{E}\Big[\int_0^{T}\int_E|\Delta U_s(e)|^2N(d s,d e)\Big]\le B(r,\varepsilon).
$$
Finally, by the definition of the compensator (see \cite[Definition 2.1.4]{D13}), we obtain
$$
 \mathbb{E}\Big[\int_0^{T}\int_E|\Delta U_s(e)|^2N(d s,d e)\Big]
 =\mathbb{E}\Big[\int_0^{T}\int_E|\Delta U_s(e)|^2\lambda(d e)ds\Big].
$$
This proves \eqref{eq:L2}. This completes the proof.
\end{proof}
Based on the above results, we now establish the existence theorem for the $L^1$ solution of equation \eqref{eq:3.1}.
\begin{theorem}\label{prop:exist}
Under assumptions (H1)-(H4), equation \eqref{eq:3.1} admits an $L^1$ solution $(Y,Z,U)$. For each integer $n>K$,
let $e_n:=v_{A\delta_n}(0),\  B_n:=B(e_n,\delta_n)$. Then $e_n\rightarrow0,\ B_n\rightarrow0$, and estimates
\begin{equation}\label{eq:Ylimit}
\begin{aligned}
 \sup_{t\in[0, T]}|Y_t^n-Y_t|\le e_n,\ \ \ \ \mathbb{P}\mbox{-a.s.},
\end{aligned}
\end{equation}
\begin{equation}\label{eq:ZUlimit}
 \mathbb{E}\Big[\int_0^T|Z_s^n-Z_s|^2d s\Big]+\mathbb{E}\Big[\int_0^T\int_E|U_s^n(e)-U_s(e)|^2\lambda(d e)d s\Big]\le B_n
\end{equation}
hold.
\end{theorem}
\begin{proof}
By the definition of $v_\kappa$ and Lemma \ref{lem:bihari}, the map $\kappa\mapsto v_\kappa(0)$ is continuous on $[0,+\infty)$. Since $\delta_n\downarrow 0$ and $B$ is continuous with $B(0,0)=0$,  we have $e_n\rightarrow0$ and $B_n\rightarrow 0$. For integers $n,\ m>K$,  we set
$$r_{n,m}:=v_{A(\delta_n+\delta_m)}(0),\ \ \ \ b_{n,m}:=B(r_{n,m},\delta_n+\delta_m).$$
Then $r_{n,m},\ b_{n,m}\rightarrow 0$ as $n,\ m\rightarrow \infty$.  From Proposition \ref{prop:det} we know that
\begin{equation}\label{eq:Ycauchy}
\begin{aligned}
 \sup_{t\in[0, T]}|Y_t^n-Y_t^m|\le r_{n,m},\ \ \ \mathbb{P}\mbox{-a.s.}
\end{aligned}
\end{equation}
Since $r_{n,m}\rightarrow0$ as $n,\ m\rightarrow \infty$, inequality \eqref{eq:Ycauchy} implies that $\{Y^n\}_{n>K}$ converges uniformly on   $[0,T]$ almost surely. Let $Y:=\lim_{n\rightarrow\infty}Y^n$. It is obvious that $Y$ is an adapted c$\mathrm{\grave{a}}$dl$\mathrm{\grave{a}}$g process. For fixed $n>K$,  letting $m\rightarrow \infty$ in \eqref{eq:Ycauchy}, we have
$$\sup_{t\in[0, T]}|Y_t^n-Y_t|\le e_n, \ \ \ \mathbb{P}\mbox{-a.s.}$$
Fix an integer  $n_0>K$. For every  $\tau\in \mathcal{T}_{0,T},$ we have $  |Y_\tau|\le|Y_\tau^{n_0}|+e_{n_0}.$ Because $Y^{n_0}$ belongs to the class $(D)$ and $e_{n_0}$ is a constant,  $Y$ is of class $(D)$ and
$$ \|Y^n-Y\|_{\mathcal{D}(0,T)}\le e_n.$$
Moreover, by Proposition \ref{prop:det}, for all integers $ n,\ m>K$, we obtain
\begin{equation}\label{eq:ZUcauchy}
\begin{aligned}
 \mathbb{E}\Big[\int_0^T|Z_s^n-Z_s^m|^2d s\Big]
 +\mathbb{E}\Big[\int_0^T\int_E|U_s^n(e)-U_s^m(e)|^2\lambda(d e)d s\Big]\le b_{n,m}.
\end{aligned}
\end{equation}
Taking $m=n_0$ in \eqref{eq:ZUcauchy} shows that $Z^n-Z^{n_0}\in \mathbb{H}^2(0,T;\mathbb{R}^d)$ and $U^n-U^{n_0}\in \mathbb{J}^2(0,T;\mathbb{R})$. Because $b_{n,m}\rightarrow0$ as $n,\ m\rightarrow\infty$, these two sequences  are Cauchy sequences in  their respective spaces. Their limits are denoted by $\widehat{Z}$ and $\widehat{U}$, respectively. Define $Z:=Z^{n_0}+\widehat{Z}$ and $U:=U^{n_0}+\widehat{U}$. Then $Z\in \mathbb{H}^2_{loc}(0,T;\mathbb{R}^d)$ and $ U\in \mathbb{G}^N_{loc}(0,T;\mathbb{R})$, since the compensation formula and the Cauchy-Schwarz inequality yield $\mathbb{J}^2(0,T;\mathbb{R})\subset \mathbb{G}^N_{loc}(0,T;\mathbb{R})$. Thus the stochastic integrals associated with $Z$ and $U$ are well defined as local martingales. For fixed $n>K$,  letting $m\rightarrow \infty$ in \eqref{eq:ZUcauchy} and using the continuity of the norms, we obtain
$$\|Z^n-Z\|^2_{\mathbb{H}^2(0,T)}+\|U^n-U\|^2_{\mathbb{J}^2(0,T)}=\lim_{m\rightarrow\infty}\big(\|Z^n-Z^m\|^2_{\mathbb{H}^2(0,T)}+\|U^n-U^m\|^2_{\mathbb{J}^2(0,T)}\big)
\le \lim_{m\rightarrow\infty}b_{n,m}=B_n.
$$
This proves \eqref{eq:ZUlimit}.

Now we prove $\mathbb{E}[\int_0^T|g(s,Y_s,Z_s)|d s]<+\infty$. Under assumptions (H1)-(H2), and inequality \eqref{eq:approxError}, for $s\in[0,T]$, we have
\begin{equation*}
\begin{aligned}
 &|g_n(s,Y_s^n,Z_s^n)-g(s,Y_s,Z_s)|\\
 \le\ &|g_n(s,Y_s^n,Z_s^n)-g(s,Y_s^n,Z_s^n)| +|g(s,Y_s^n,Z_s^n)-g(s,Y_s,Z_s^n)| +|g(s,Y_s,Z_s^n)-g(s,Y_s,Z_s)|\\
 \le\ & a_s\delta_n+a_s\rho(|Y_s^n-Y_s|)+L|Z_s^n-Z_s|.
\end{aligned}
\end{equation*}
By the uniform bound on $Y^n-Y$ and the Cauchy-Schwarz inequality, we obtain
\begin{equation}\label{eq:driftLimit}
\begin{aligned}
 \mathbb{E}\Big[\int_0^T|g_n(s,Y_s^n,Z_s^n)-g(s,Y_s,Z_s)|d s\Big]
 \le\ & A\delta_n+A\rho(e_n)+L\mathbb{E}\Big[\int_0^T|Z_s^n-Z_s|d s\Big]\\
\le\ & A\delta_n+A\rho(e_n)+L\sqrt{TB_n}\rightarrow0.
\end{aligned}
\end{equation}
By Lemma \ref{lem:approx} and Remark \ref{re3.1}, we have $\mathbb{E}[\int_0^T|g_n(s,Y^n_s,Z^n_s)|d s]<+\infty$ for every $n>K$. It follows from inequality \eqref{eq:driftLimit} that $\mathbb{E}[\int_0^T|g(s,Y_s,Z_s)|d s]<+\infty.$

For $t\in[0,T]$, we define 
$ M_t^n:=\int_0^tZ_s^nd W_s+ \int_0^t\int_{E}U_s^n(e)\tilde{N}(d s,d e), \
 M_t:=\int_0^tZ_sd W_s+\int_0^t\int_{E}U_s(e)\tilde{N}(d s,d e).$
By equation \eqref{eq:ZUlimit}, we know that $M^n-M$ is square integrable. By equation \eqref{eq:ZUlimit} and Doob's inequality, we obtain
\begin{equation}\label{eq:Mlimit}
\begin{aligned}
 \mathbb{E}\Big[\sup_{t\in[0, T]}|M_t^n-M_t|^2\Big]\le 4\mathbb{E}[|M_T^n-M_T|^2]\le4B_n\rightarrow0.
 \end{aligned}
\end{equation}
By estimates \eqref{eq:driftLimit} and \eqref{eq:Mlimit}, we know that we can choose an increasing subsequence $n_j$ such that $\int_0^T|g_{n_j}(s,Y_s^{n_j},Z_s^{n_j})-g(s,Y_s,Z_s)|ds\rightarrow 0,\ \mbox{a.s.}$, and $\sup_{t\in[0, T]}|M_t^{n_j}-M_t|\rightarrow0,\ \mbox{a.s.}$ Together with the  uniform convergence of $Y^{n_j}$ to $Y$,
it is easy to verify that $(Y,Z,U)$ is a solution of equation \eqref{eq:3.1} and $Y$ is of class $(D)$.

Finally, we define $b:=\mathbb{E}[|\xi|]+\mathbb{E}[\int_0^T|g(s,Y_s,Z_s)|d s]<+\infty$. Applying Lemma \ref{lem:frac} to  equation \eqref{eq:3.1}, we have
\begin{equation}\label{eq:finalMom}
\begin{aligned}
\mathbb{E}\Big[\sup_{t\in[0,T]}|Y_t|^\beta\Big]\le\frac{b^\beta}{1-\beta},\ \ \
 \|Z\|_{\mathbb{H}^\beta(0,T)}+\|U\|_{\mathbb{J}_N^\beta(0,T)}\le C_\beta b^\beta,
 \ \ \ 0<\beta<1.
\end{aligned}
\end{equation}
Thus $(Y,Z,U)$ is an $ L^1$ solution of equation \eqref{eq:3.1}. This completes the proof.
\end{proof}
Finally, we present the uniqueness theorem.
\begin{theorem}\label{prop:unique}
Under assumptions (H1)-(H4), equation \eqref{eq:3.1} has at most one $L^1$ solution.
\end{theorem}
\begin{proof}
Let $(Y^1,Z^1,U^1)$ and $(Y^2,Z^2,U^2)$ be two $L^1$ solutions with the same terminal value $\xi$.
For $t\in[0,T]$, we define
$$ \Delta Y_t:=Y^1_t-Y^2_t,\ \ \ \ \Delta Z_t:=Z^1_t-Z^2_t,\ \ \ \ \Delta U_t:=U_t^1-U_t^2,$$
$$Q_t:=\int_0^t\Delta Z_sd W_s+\int_0^t\int_E\Delta U_s(e)\tilde{N}(ds,de).$$
Then we have
\begin{equation}\label{eq:3.38}
\begin{aligned}
 \Delta Y_t=\int_t^T\bigl(g(s,Y_s^1,Z_s^1)-g(s,Y_s^2,Z_s^2)\bigr)d s-(Q_T-Q_t),\ \  \ t\in[0,T].
\end{aligned}
\end{equation}
Applying the proof of Lemma \ref{lem:boost} to equation \eqref{eq:3.38} with $\varepsilon=0$, we obtain  $\Delta Y\in\mathbb S^p(0,T;\mathbb{R})$ for $1<p<\min\{2,\frac{1}{\alpha}\}$.
By repeating the measure transformation in Lemma \ref{lem:girsanov}, we can construct an equivalent probability measure $\mathbb Q$ under which $\Delta Y$ belongs to class $(D)$,\ $\widehat{Q}$ is a uniformly integrable martingale, and
\begin{equation}\label{eq:uniqueEq}
\begin{aligned}
 \Delta Y_t=\int_t^T\widehat f_sd s-(\widehat{Q}_T-\widehat{Q}_t),\ \ \ \ t\in[0,T],
\end{aligned}
\end{equation}
where $ \widehat{f}_s:=g(s,Y_s^1,Z_s^1)-g(s,Y_s^2,Z_s^1)$ and $ \widehat{Q}_s:=\int_0^s\Delta Z_rd W_r^{\mathbb{Q}}+\int_0^s\int_E\Delta U_r(e) \tilde{N}(dr,de).$ Moreover, $|\widehat{f}_s|\le a_s\rho(|\Delta Y_s|),\ d\mathbb{P}\times ds\mbox{-a.e.}$ Repeating Step 1 of the proof of Proposition \ref{prop:det} with $\varepsilon=0$, we know that $\Delta Y=0,\ \mathbb{P}\mbox{-a.s.}$ By equation \eqref{eq:3.38}, we have
$$Q_t=\int_0^t\bigl(g(s,Y_s^1,Z_s^1)-g(s,Y_s^2,Z_s^2)\bigr)ds,\ \ \ t\in[0,T].$$
Thus $Q$  is a continuous local martingale and has finite variation, so $Q=0$. Hence,
$$
0=[Q]_T=\int_0^T|\Delta Z_s|^2ds+\int_0^T\int_E|\Delta U_s(e)|^2N(ds,de).
$$
The compensation  identity for  nonnegative  predictable integrands  gives
$$\mathbb E\Big[\int_0^T\int_E|\Delta U_s(e)|^2\lambda(de)ds\Big]=0.$$
Therefore, $\Delta Z=0$ and $\Delta U=0$. This completes the proof.
\end{proof}

\section*{Acknowledgments}
Juan Li is supported by the Key R\&D Program of Shandong Province, P.R. China (No. \mbox{2026CXPT234}), the NSF of China (Nos. W2511002 and 12031009), and the NSF of Shandong Province (No. ZR2023ZD35).

\end{document}